\documentclass[12pt]{article}
\usepackage{graphicx} 
\usepackage[english]{babel}
\usepackage[margin=1in]{geometry}
\usepackage{authblk}
\usepackage{xcolor}
\usepackage{amsmath}
\usepackage{comment}
\usepackage{amsthm}
\usepackage{amssymb}
\usepackage{microtype}
\usepackage{bbm}

\usepackage[
    backend=biber,
    style=alphabetic,
    maxcitenames=50,
    maxalphanames=50,
    maxbibnames=50
]{biblatex}
\usepackage{amsmath}
\usepackage{graphicx}
\usepackage{tikz}
\usetikzlibrary{arrows.meta}
\usetikzlibrary{calc, positioning, shapes, arrows, backgrounds}

\newcommand{\I}{\text{I}}

\DeclareMathOperator{\diam}{diam}
\DeclareMathOperator{\lip}{Lip}

\DeclareMathOperator{\supp}{supp}

\theoremstyle{plain}
\newtheorem{theorem}{Theorem}

\newtheorem{lemma}[theorem]{Lemma}
\newtheorem{prop}[theorem]{Proposition} 
\newtheorem{cor}[theorem]{Corollary}

\newtheorem*{question*}{Question}

\newtheorem*{acknowledgements}{Acknowledgments}
\newtheorem*{disclosure}{Disclosure}

\theoremstyle{definition}
\newtheorem{definition}{Definition}

\theoremstyle{remark}
 
\newtheorem{remark}{Remark}

\numberwithin{theorem}{section}
\numberwithin{equation}{section}
\numberwithin{definition}{section}

\title{Wasserstein Distance Between Equilibrium States and Dynamical Cohomology}
\author{Thomas Aloysius O'Hare}

\begin{document}

\maketitle

\begin{abstract}
    For subshifts of finite type and Anosov diffeomorphisms, we prove that equilibrium states which are close in the Wasserstein sense must correspond to potentials which are close to cohomologous modulo constants. Together with the EKP inequality, this shows that potentials whose equilibrium states have nearly maximal metric entropy are quantitatively close to being cohomologous to constants.
\end{abstract}

\section{Introduction}
Let $(X,d)$ be a compact metric space, and $f\colon X\to X$ a H\"older continuous function. Given a continuous function $\varphi\colon X\to\mathbb{R}$ and an $f$-invariant Borel probability measure $\mu$, we define the metric pressure of $\varphi$ and $\mu$ to be
\begin{equation*}
    P_\mu(\varphi)=h_\mu(f)+\int\varphi \ d\mu,
\end{equation*}
where $h_\mu(f)$ is the metric entropy of $\mu$, and we define the (topological) pressure of $\varphi$ as the supremum of the metric pressures over all $f$-invariant Borel probability measures:
\begin{equation}
\label{eqn: Variational Principle}
    P(\varphi):=\sup_{\mu}P_{\mu}(\varphi)=\sup_\mu\left\{h_\mu(f)+\int\varphi \ d\mu\right\}.
\end{equation}
By the variational principle, the above definition of the topological pressure is equivalent to the traditional definition in terms of separated and spanning sets.

An invariant measure $\mu_{\varphi}$ is called an \emph{equilibrium state} for $\varphi$ if it realizes the supremum in \eqref{eqn: Variational Principle}. A natural and central problem in thermodynamic formalism is to determine the existence and uniqueness of equilibrium states for various systems $(X,f)$ and potentials $\varphi\colon X\to\mathbb{R}$. In \cite{Bowen_1974}, Bowen showed that if $f\colon X\to X$ is an expansive homeomorphism satisfying the specification property, and $\varphi\colon X\to \mathbb{R}$ satisfies what is now known as the Bowen property (which in particular always holds when $f$ is Anosov and $\varphi$ is H\"older), then $\varphi$ has a unique equilibrium state $\mu_\varphi$. The systems and potentials we consider in this paper satisfy these axioms and so from here on out we will always assume that there exists a unique equilibrium state corresponding to every H\"older potential. Nevertheless, we remark that considerable work has been done to establish existence and uniqueness of equilibrium states under weaker hypotheses, in particular, see the surveys \cite{Climenhaga2017,Climenhaga_ThompsonSurvey} and the references therein.

Therefore, if we let $\mathcal{M}_{ES}(X,f,\alpha)$ denote the space of all equilibrium states corresponding to $\alpha$-H\"older potentials, then we have a well-defined map
\begin{align*}
    \Phi\colon C^{\alpha}(X)&\to \mathcal{M}_{ES}(X,f,\alpha)\\
    \Phi(\varphi)&=\mu_{\varphi}.
\end{align*}

A natural question is whether the map $\Phi$ is injective. However, there are two obvious defects to injectivity. First, if we change $\varphi$ by adding a constant value $c$, then for any $f$-invariant measure $\mu$, $P_\mu(\varphi+c)=P_\mu(\varphi)+c$, and hence the supremum of $P_\mu(\varphi+c)$ and $P_\mu(\varphi)$ are attained by the same measure. Hence if two potentials differ by a constant value, they have the same equilibrium state.

The second defect requires a definition. We say that a function $\varphi$ is an $\alpha$-H\"older \emph{coboundary} over $f$ if there exists $u\in C^\alpha(X)$ such that $\varphi=u\circ f-u$, and we say that two functions $\varphi_1$ and $\varphi_2$ are \emph{cohomologous} if their difference is a coboundary: $\varphi_1-\varphi_2=u\circ f-u$ for some $u\in C^\alpha(X)$. If $\varphi_1$ and $\varphi_2$ are cohomologous, then it follows that for any invariant measure $\mu$ we have
\begin{equation*}
    \int\varphi_1 \ d\mu=\int\varphi_2 \ d\mu,
\end{equation*}
from which it follows immediately that an equilibrium state of $\varphi_1$ must also be an equilibrium state for $\varphi_2$. Note also that in this case we have $P(\varphi_1)=P(\varphi_2)$. 

We now specialize to the case of Anosov diffeomorphisms. A $C^1$-diffeomorphism $f\colon M\to M$ of a compact manifold $M$ is called an \emph{Anosov diffeomorphism} if there exists a continuous $df$-invariant splitting of the tangent bundle 
\begin{equation}
    \label{eqn: Tangent Bundle Anosov}
    TM=E^s\oplus E^u
\end{equation}
together with constants $C\ge1$, $0<\lambda<1$ such that for every $x\in M$ and $n\in\mathbb{N}$,
\begin{equation}
    \label{eqn: Anosov Conditions}
    \|d_xf^n|_{E^s(x)}\|,\ \|d_xf^{-n}|_{E^u(x)}\|\leq C\lambda^n.
\end{equation}
In this important setting, Bowen showed \cite{Bowen74Book} that the only obstructions to injectivity of $\Phi\colon C^\alpha(M)\to\mathcal{M}_{ES}(M,f,\alpha)$ are those described above:
\begin{theorem}[\cite{Bowen74Book} Proposition 4.5]
\label{thm: Bowen ES Anosov}
    Let $\varphi_1,\varphi_2\colon M\to\mathbb{R}$ be two $\alpha$-H\"older continuous functions $(0<\alpha\le1)$. Then $\mu_{\varphi_1}=\mu_{\varphi_2}$ if and only if there exists a $C^\alpha$ function $u\colon M\to\mathbb{R}$ and a constant $c\in\mathbb{R}$ such that $\varphi_1-\varphi_2=u\circ f-u+c$. Moreover, we must have $c=P(\varphi_1)-P(\varphi_2)$.
\end{theorem}

Thus, if we define an equivalence relation on $C^\alpha(M)$ by $\varphi_1\sim\varphi_2$ if and only if $\varphi_1-\varphi_2=u\circ f-u+c$ for some $u\in C^\alpha$ and some constant $c\in\mathbb{R}$, then $\Phi$ descends to an injective map
\begin{equation}
    \Tilde{\Phi}\colon C^\alpha(M)/{\sim}\to\mathcal{M}_{ES}(M,f,\alpha).
\end{equation}

The goal of this paper is to obtain a quantitative version of Theorem \ref{thm: Bowen ES Anosov}. To state this, we must first define the metric on $\mathcal{M}_{ES}(M,f,\alpha)$.
\begin{definition}
    \label{def: Wasserstein}
    The Wasserstein distance between two Borel probability measures $\mu$ and $\nu$ on a metric space $(X,d)$, denoted by $W_1(\mu,\nu)$, is
    \begin{equation}
        \label{eqn: Wasserstein}
        W_1(\mu,\nu):=\sup_{Lip(k)\leq1}\left|\int k\ d\mu-\int k\ d\nu\right|.
    \end{equation}
\end{definition}
Equivalently, for any Lipschitz function $k\colon X\to\mathbb{R}$ we have
\begin{equation*}
    \left|\int k\ d\mu-\int k\ d\nu\right|\leq Lip(k)W_1(\mu,\nu).
\end{equation*}
It is well known that equilibrium states depend weak$^*$ continuously on the potential in the hyperbolic settings we consider, and hence $\Phi\colon(C^\alpha,\|\cdot\|_{C^{\alpha}})\to(\mathcal{M}_{ES}(M,f,\alpha), W_1(\cdot,\cdot))$ is continuous. In fact, this can be improved to a local Lipschitz bound of the form
\begin{equation*}
    W_1(\mu_{\varphi_1},\mu_{\varphi_2})\leq C(\varphi_1)\|\varphi_1-\varphi_2\|_{C^\alpha},
\end{equation*}
where the constant $C(\varphi_1)>0$ depends on a neighborhood of $\varphi_1$, using analyticity of the pressure function (for instance \cite[Theorem 10.10]{Jakšić_2011} suffices).
In fact, Giulietti, Kloeckner, Lopes, and Marcon \cite{CalculusThermodynamics} proved various analytic properties of this mapping for systems in which the conclusions of the Ruelle-Perron-Frobenius theorem hold (in particular, smooth expanding maps and subshifts of finite type, see Section \ref{sec: Subshifts}). We also mention the work of Bhullar \cite{BHULLAR_2026} who proved continuity of the map $\varphi\to\mu_\varphi$ with respect to the Ornstein $\Bar{d}$-metric on the space of measures for some countable shifts, and a very recent preprint of Maxmud \cite{maxmud2026effectiveintrinsicergodicitytransportentropy} which improved this to $1/2$-H\"older continuity with respect to the $\Bar{d}$-metric.

Finally, if $\varphi_1,\varphi_2$ are two $C^\alpha$ potentials on $M$, we define their distance in $C^\alpha$ cohomology modulo constants by
\begin{equation}
    \label{eqn: Distance between cohomology}
    \|\varphi_1-\varphi_2\|_{C^\alpha/{\sim}}:=\inf_{u\in C^\alpha,c\in\mathbb{R}}\|\varphi_1-\varphi_2-u\circ f+u+c\|_{C^\alpha}.
\end{equation}
Our main theorem says that there exists a $0<\beta<\alpha$ such that $\|\varphi_1-\varphi_2\|_{C^\beta/{\sim}}$ can be controlled in terms of the Wasserstein distance between the equilibrium states, or equivalently, says that the inverse $\Tilde{\Phi}^{-1}$ is H\"older continuous. 
\begin{theorem}
\label{thm: Anosov Wasserstein}
    Let $M$ be a closed connected manifold and let $f\colon M\to M$ be a $C^{1+}$ transitive Anosov diffeomorphism. 
    Fix constants $L>0$ and $0<\alpha\leq1$. Then there exist constants $C>0$, $0<\beta<\alpha$, and $0<\gamma<1$ such that for every $\varphi_1,\varphi_2\in C^\alpha(M)$ with $\|\varphi_1\|_\alpha,\|\varphi_2\|_\alpha\leq L$, we have
    \begin{equation}
        \label{eqn: Wasserstein Control over Cohomology Anosov}
        \|\varphi_1-\varphi_2\|_{C^{\beta}/{\sim}}\leq C W_{1}(\mu_{\varphi_1},\mu_{\varphi_2})^\gamma,
    \end{equation}
    where $W_{1}(\cdot,\cdot)$ denotes the Wasserstein distance with respect to $Lip(M)$.
\end{theorem}
Here $C^{1+}$ means that $f$ is $C^1$ and $df$ is H\"older continuous with some unspecified exponent. Note that while we assume our potentials are $C^\alpha$, the conclusion is that $\varphi_1-\varphi_2$ is only close to being a $C^\beta$-coboundary.

The key step in the proof of Theorem \ref{thm: Anosov Wasserstein} is to construct a \emph{weak section} of the map $C^\alpha(M)\to C^\alpha/{\sim}$ sending $\varphi$ to its cohomology class $[\varphi]$. To be precise, we construct a map $C^\alpha(M)/{\sim}\to C^\beta(M)$ for some $0<\beta<\alpha$ such that, given a $C^\alpha$ cohomology class of potentials $[\varphi]$, we construct an explicit element $\hat \varphi_\chi$ in the $C^\beta$ cohomology class using just the equilibrium state $\mu_\varphi$, and a choice of an auxiliary compactly supported cutoff function $\chi:[0,\infty)\to[0,1]$ (Propositions \ref{prop: Distinguished Jacobian} and \ref{prop: Distinguished Cohomology Rep}). The problem is then reduced to estimating $\|\hat{\varphi}_{1,\chi}-\hat \varphi_{2,\chi}\|_{C^\beta}$ in terms of $W_1(\mu_{\varphi_1},\mu_{\varphi_2})$, which follows from the choice of section $\varphi\mapsto\hat{\varphi}_\chi$.

In \cite{Kadyrov2015}, Kadyrov showed that the Wasserstein distance between the measure of maximal entropy $\mu_{\mathsf{MME}}$ of an Anosov diffeomorphism and any other invariant measure can be controlled by the entropy difference:
\begin{prop}
    \label{lem: Intrinsic Ergodicity}
    Let $f\colon M\to M$ be a $C^{1+}$ transitive Anosov diffeomorphism with measure of maximal entropy $\mu_{\mathsf{MME}}$ and topological entropy $h_{top}(f)$. There exists a constant $C>0$ such that for any $f$-invariant measure $\mu$, we have
    \begin{equation}
        \label{eqn: Intrinsic Ergodicity}
        W_1(\mu_{\mathsf{MME}},\mu)\leq C\left(h_{top}(f)-h_\mu(f) \right)^{1/2}
    \end{equation}
\end{prop}
This generalizes earlier work of Polo \cite{Polo} who obtained the same result with the exponent $1/3$ instead of $1/2$. It has since been extended by R\"uhr and Sarig \cite{Ruhr_Sarig}, who named such an inequality an \emph{EKP inequality} (standing for Einsiedler--Kadyrov--Polo), and replaced the measure of maximal entropy with an equilibrium state, and replaced the entropy bound by a pressure bound. Moreover, they proved the EKP inequality for certain countable state shifts.

Together with Theorem \ref{thm: Anosov Wasserstein}, the EKP inequality allows us to estimate how close a potential $\varphi$ is to being cohomologous to a constant purely in terms of the metric entropy of its equilibrium state:
\begin{cor}
    \label{cor: Entropy Bound on Cohomology}
    Let $f\colon M\to M$ be a $C^{1+}$ transitive Anosov diffeomorphism with measure of maximal entropy $\mu_{\mathsf{MME}}$ and topological entropy $h_{top}(f)$. Fix constants $L>0$ and $0<\alpha\leq1$. Then there exist constants $C>0$, $0<\beta\le\alpha$, and $0<\gamma<1$ such that for every $\varphi\in C^\alpha(M)$ with $\|\varphi\|_\alpha\leq L$, we have
    \begin{equation}
        \label{eqn: Entropy Bound on Cohomology}
        \|\varphi\|_{C^{\beta}/{\sim}}\leq C\left(h_{top}(f)-h_{\mu_\varphi}(f)\right)^\gamma.
    \end{equation}
\end{cor}
Thus, a potential (within a fixed bounded H\"older class) whose equilibrium state has metric entropy close to the topological entropy must be quantitatively close to being a coboundary modulo constants. This result is in a similar vein as finite Liv\v sic theorems, which seek to construct approximate solutions to cohomological equations with explicit control on the error in terms of how many periodic orbits the potential vanishes over. See for instance \cite{katok1990approximate,pollicott2004livsic,gouezel2021classical,drach2025unmarked,finitelivshitstheoremlocal}. 
To the best of the author's knowledge, Corollary \ref{cor: Entropy Bound on Cohomology} is the first result to obtain approximate solutions to the cohomological equation in terms of a single numerical invariant, namely the metric entropy of the equilibrium state.

We next consider the case of subshifts of finite type $(\Sigma_A^+,d_\theta,\sigma)$, which we will define more precisely in Section \ref{sec: Subshifts}. In this case, it is a result of Bowen \cite{Bowen74Book} that the above two obstructions to injectivity are the only obstructions:
\begin{theorem}[\cite{Bowen74Book} Theorem 1.28]
\label{thm: Bowen ES}
    Let $\varphi_1,\varphi_2\colon \Sigma_A^+\to\mathbb{R}$ be two Lipschitz continuous functions with respect to the $d_\theta$-metric. Then $\mu_{\varphi_1}=\mu_{\varphi_2}$ if and only if there exists a Lipschitz continuous $u\colon\Sigma_A^+\to\mathbb{R}$ and a constant $c\in\mathbb{R}$ such that $\varphi_1-\varphi_2=u\circ\sigma-u+c$. Moreover, we must have $c=P(\varphi_1)-P(\varphi_2)$.
\end{theorem}
Thus, if we define an equivalence relation on $\mathcal{F}_\theta^+$ (the space of Lipschitz functions $k\colon\Sigma_A^+\to\mathbb{R}$ with respect to $d_\theta$) by $\varphi_1\sim\varphi_2$ if and only if $\varphi_1-\varphi_2=u\circ\sigma-u+c$ for some Lipschitz $u\colon\Sigma_A^+\to\mathbb{R}$ and some constant $c\in\mathbb{R}$, then $\Phi$ descends to an injective map
\begin{equation}
    \Tilde{\Phi}\colon\mathcal{F}_\theta^+/{\sim}\to\mathcal{M}_{ES}(\Sigma_A^+,\sigma,d_\theta).
\end{equation}
We will prove the analogue of Theorem \ref{thm: Anosov Wasserstein} for subshifts.

If $\varphi_1,\varphi_2$ are two Lipschitz potentials on $\Sigma_A^+$, we define their distance up to coboundaries and constants by
\begin{equation}
    \label{eqn: Distance between cohomology}
    \|\varphi_1-\varphi_2\|_{\mathcal{F}_\theta^+/{\sim}}:=\inf_{u\in\mathcal{F}_\theta^+,c\in\mathbb{R}}\|\varphi_1-\varphi_2-u\circ\sigma+u+c\|_{\theta}.
\end{equation}

\begin{theorem}
\label{thm: Main Theorem}
    Let $\sigma\colon\Sigma_A^+\to\Sigma_A^+$ be a mixing subshift of finite type. Fix constants $L>0$ and $0<\theta<1$. For every $0<\alpha<1$ there exist constants $C>0$ and $0<\gamma<1$ such that if $\varphi_1,\varphi_2\in\mathcal{F}_{\theta}^+$ are such that $\|\varphi_1\|_{\theta},\|\varphi_2\|_{\theta}\leq L$, then
    \begin{equation}
        \label{eqn: Wasserstein Control over Cohomology}
        \|\varphi_1-\varphi_2\|_{\mathcal{F}_{\theta^\alpha}^+/{\sim}}\leq CW_\theta(\mu_{\varphi_1},\mu_{\varphi_2})^\gamma,
    \end{equation}
    where $W_\theta(\cdot,\cdot)$ is the Wasserstein distance with respect to $\mathcal{F}_\theta^+$.
\end{theorem}
Note that the Lipschitz norm with respect to the $d_{\theta^\alpha}$-metric in \eqref{eqn: Wasserstein Control over Cohomology} is the same as the $\alpha$-H\"older norm with respect to the $d_\theta$-metric.

We can also extend Theorem \ref{thm: Main Theorem} to two-sided shifts, denoted by $\Sigma_A$, by standard arguments:
\begin{cor}
\label{cor: Two Sided Wasserstein}
     Let $\sigma\colon\Sigma_A\to\Sigma_A$ be a mixing subshift of finite type. Fix constants $L>0$ and $0<\theta<1$. For every $0<\alpha<1$ there exist constants $C>0$, and $0<\gamma<1$ such that if $\varphi_1,\varphi_2\in\mathcal{F}_{\theta}$ are such that $\|\varphi_1\|_{\theta},\|\varphi_2\|_{\theta}\leq L$, then
    \begin{equation}
        \label{eqn: Wasserstein Control over Cohomology Two Sided}
        \|\varphi_1-\varphi_2\|_{\mathcal{F}_{\theta^{\frac{\alpha}{2}}}/{\sim}}\leq CW_{\theta}(\mu_{\varphi_1},\mu_{\varphi_2})^\gamma,
    \end{equation}
    where $W_\theta(\cdot,\cdot)$ is the Wasserstein distance with respect to $\mathcal{F}_{\theta}$.
\end{cor}

\subsection{Outline}
\label{sec: Outline}
In Section \ref{sec: Preliminaries} we recall some preliminary facts regarding subshifts of finite type and Anosov diffeomorphisms. Of particular importance for the proof of Theorem \ref{thm: Anosov Wasserstein} are properties of conditional measures of equilibrium states that are scattered across the literature.

The main ideas behind the proofs of Theorems \ref{thm: Main Theorem} and \ref{thm: Anosov Wasserstein} are similar; however, the case of subshifts of finite type is significantly less technical. Therefore,
in Section \ref{sec: Proof of Subshift Theorem} we prove Theorem \ref{thm: Main Theorem}, which serves as a warm-up to Section \ref{sec: Proof of Anosov Wasserstein}, in which we prove Theorem \ref{thm: Anosov Wasserstein}. 

One approach to proving Theorem \ref{thm: Anosov Wasserstein} is to code the Anosov diffeomorphism $f$ by a subshift of finite type and deduce Theorem \ref{thm: Anosov Wasserstein} as a corollary of Theorem \ref{thm: Main Theorem}. However, there are two non-trivialities in this approach. The first is that lifting measures through the coding does not preserve the Wasserstein distance, and so additional work would be needed to bound the Wasserstein distance of the coded equilibrium states by some power of the Wasserstein distance on the manifold. The second difficulty is that a coboundary $u\circ\sigma-u$ for the subshift does not necessarily descend to a H\"older coboundary over $f$. While neither of these difficulties are necessarily insurmountable, we opt to instead prove Theorem \ref{thm: Anosov Wasserstein} without coding. We hope that the method of proof presented here is more amenable to generalizations where coding is not available.

\begin{disclosure}
    OpenAI's ChatGPT 6 (Astra) was used to assist in literature reviews, routine calculations, and revisions, but was not used to assist in the writing process.
    All suggestions made by AI were thoroughly reviewed by the author before being implemented in any form, and the author takes full responsibility for the mathematical content of the final manuscript. 
\end{disclosure}

\begin{acknowledgements}
    The author would like to thank Vaughn Climenhaga for helpful discussions and for suggesting the approach to Theorem \ref{thm: Main Theorem} which ultimately worked. The author was supported by the National Science Foundation under the NSF award No.\ DMS-2136217.
\end{acknowledgements}

\section{Preliminaries}
\label{sec: Preliminaries}
\subsection{Subshifts of Finite Type}
\label{sec: Subshifts}
We begin by reviewing the basic definitions of subshifts of finite type and transfer operators. For a more detailed treatment, see Baladi \cite{Baladi} and Parry and Pollicott \cite{Parry_Pollicott}.
Let $A$ be an irreducible and aperiodic $m\times m$ $0,1$-matrix, which we will refer to as a transition matrix, and consider the set
\begin{equation*}
    \Sigma_A^+:=\{x\in\{1,\cdots,m\}^{\mathbb{Z}_{\geq0}}\hspace{1mm}|\hspace{1mm} A(x_i,x_{i+1})=1,\forall i\geq 0\}.
\end{equation*}

We interpret $\Sigma_A^+$ as the set of all sequences over $m$ symbols that are allowed by the transition matrix $A$. Consider the left shift map $\sigma_A^+\colon\Sigma_A^+\rightarrow\Sigma_A^+$ defined by 
$(\sigma_A^+(x))_n=x_{n+1}$. We refer to the dynamical system 
$(\Sigma_A^+,\sigma_A^+)$ as a one-sided subshift of finite type.
When our transition matrix is clear we shall denote the left shift map simply as $\sigma$. 

Given $x,y\in\Sigma_A^+$, $x\neq y$, let $N(x,y)=\max\{n\geq0\ |\ x_i=y_i,\ 0\leq i<n\}$ and set $d_\theta(x,x)=0$. That is, $N(x,y)$ is the position of the first symbol at which $x$ and $y$ differ. Given any $0<\theta<1$ we may topologize $\Sigma_A^+$ with the metric 
\begin{equation}
    \label{eqn: Theta Metric}
    d_{\theta}(x,y)=\theta^{N(x,y)}.
\end{equation}
Notice that with respect to this metric, $\sigma$ is a $\theta^{-1}$-expansion, as it reduces the number of symbols that $x$ and $y$ agree on by one (assuming $N(x,y)>0$). Let $\mathcal{F}_\theta^+$ denote the Banach space of all functions $\phi\colon\Sigma_A^+\rightarrow\mathbb{C}$ which are Lipschitz continuous with respect to the $d_\theta$-metric. We let $|\cdot|_0$ denote the supremum norm, and we let $|\cdot|_\theta$ and $\|\cdot\|_\theta:=|\cdot|_0+|\cdot|_\theta$ denote the Lipschitz seminorm and Lipschitz norm with respect to the $d_\theta$-metric, respectively. For $1\leq a\leq m,$ let $[a]=\{x\in\Sigma_A^+\ |\ x_0=a\}$, which we call the $1$-cylinder set at $a$. Given $n$ symbols $1\leq a_0,\cdots,a_{n-1}\leq m$ we define the $n$-cylinder at $a^{(n)}=(a_0,\cdots,a_{n-1})$ to be the set
$[a^{(n)}]=\{x\in\Sigma_A^+\ |\ x_0=a_0,\ x_1=a_1,\cdots,x_{n-1}=a_{n-1}\}$. Note that $[a^{(n)}]$ is empty if there exists $1\leq i\leq n-1$ such that $A(a_{i-1},a_i)=0$, i.e., the cylinder $[a^{(n)}]$ requires a transition not permitted by the matrix $A$.

\begin{lemma}
\label{lem: Lipschitz bound on Cylinder Set}
    For any $n$-cylinder $[a^{(n)}]$ and $0<\theta<1$, $\chi_{[a^{(n)}]}\in\mathcal{F}_\theta^+$ and $|\chi_{[a^{(n)}]}|_\theta\leq\theta^{-(n-1)}$. Furthermore, for any $k\in\mathcal{F}_\theta^+$, we have
    \begin{equation*}
        |k\chi_{[a^{(n)}]}|_\theta\leq \theta^{-n}\|k\|_\theta.
    \end{equation*}
\end{lemma}

A key tool in understanding equilibrium states and their statistical properties is the Ruelle transfer operator:
\begin{definition}
    Let $\varphi\in\mathcal{F}_\theta^+$ be real-valued. The \emph{transfer operator with weight $\varphi$}, denoted by $\mathcal{L}_\varphi\colon\mathcal{F}_\theta^+\to\mathcal{F}_\theta^+$, is defined by the formula
    \begin{equation*}
        (\mathcal{L}_\varphi k)(x)=\sum_{\sigma(y)=x}e^{\varphi(y)}k(y),
    \end{equation*}
    for $k\in\mathcal{F}_\theta^+$. The transfer operator is said to be normalized if $\mathcal{L}_\varphi1=1$, where $1(x)\equiv1$ is the constant function equal to $1$.
\end{definition}

Given a $1$-cylinder $[a]$, we define the inverse branch at $[a]$ by $\sigma^{-1}_{[a]}((x_0,x_1,\cdots))=(a,x_0,x_1\cdots)$, where the domain is the set of all $x\in\Sigma_A^+$ whose first symbol $x_0$ can be preceded by $a$, i.e., $A(a,x_0)=1$. We let $X_a=\{x\in\Sigma_A^+\ |\ A(a,x_0)=1\ \}.$ Each inverse branch is a contraction by a factor of $\theta$, and the transfer operator can equivalently be expressed as a weighted sum over all inverse branches:
\begin{equation*}
    (\mathcal{L}_\varphi k)(x)=\sum_{1\leq a\leq m,\ x\in X_a}e^{\varphi(\sigma^{-1}_{[a]}(x))}k(\sigma^{-1}_{[a]}(x)).
\end{equation*}
When using this notation, we will often drop the notation $x\in X_a$, with the implicit understanding that we only sum over the well-defined inverse branches at any given point. Notice that iterates of the transfer operator satisfy
\begin{equation*}
    (\mathcal{L}^n_{\varphi}k)(x)=\sum_{\sigma^n(y)=x}e^{S_n\varphi(y)}k(y)=\sum_{|[a^{(n)}]|=n}e^{S_n\varphi(\sigma^{-n}_{[a^{(n)}]}(x))}k(\sigma^{-n}_{[a^{(n)}]}(x)),
\end{equation*}
where the last sum ranges over all admissible $n$-cylinders.
\begin{theorem}[Ruelle-Perron-Frobenius Theorem]
\label{thm: RPF}
    Let $\varphi\in\mathcal{F}_\theta^+$. Then $\mathcal{L}_\varphi$ is a quasi-compact operator on $\mathcal{F}_\theta^+$, with a unique maximal simple eigenvalue $e^{P(\varphi)}$ and essential spectral radius at most $\theta e^{P(\varphi)}$. Furthermore, the eigenfunction $h\in\mathcal{F}_\theta^+$ corresponding to $e^{P(\varphi)}$ ($\mathcal{L}_\varphi h=e^{P(\varphi)}h$) is strictly positive, and the corresponding eigenfunctional $\nu_\varphi$ for the adjoint ($\mathcal{L}_\varphi^*\nu_\varphi=e^{P(\varphi)}\nu_\varphi$) is actually a measure. Finally, if we normalize so that $\nu_\varphi(\Sigma_A^+)=1$ and $\int h\ d\nu_\varphi=1$, then    
    the equilibrium state $\mu_\varphi$ of $\varphi$ is given by $d\mu_\varphi=h\ d\nu_\varphi$.
\end{theorem}

We similarly define two-sided subshifts of finite type as the collection of all admissible bi-infinite sequences:
\begin{equation*}
    \Sigma_A:=\{x\in\{1,\cdots,m\}^{\mathbb{Z}}\hspace{1mm}|\hspace{1mm} A(x_i,x_{i+1})=1,\forall i\in\mathbb{Z}\}.
\end{equation*}
The left shift operator $\sigma\colon\Sigma_A\to\Sigma_A$ is defined in exactly the same way as before, with the key difference being that $(\Sigma_A,\sigma)$ is an invertible system. Given $0<\theta<1$ we define a metric on $\Sigma_A$ as before by first defining $N(x,y)=\max\{n\geq0\ |\ x_i=y_i,\ |i|<n\}$ and then setting
\begin{equation*}
    d_\theta(x,y)=\theta^{N(x,y)}.
\end{equation*}
Likewise, for an element $a\in\Sigma_A$, we define the centered $n$-cylinder at $a$ to be the set
$[a^{(n)}]=\{x\in\Sigma_A\ |\ x_j=a_j,\ |j|<n\}$.

Finally, we state one last lemma due to Sinai \cite{YakovGSinai_1972} which will be used to deduce Corollary \ref{cor: Two Sided Wasserstein} (see also \cite{Baladi} Lemma 1.3):
\begin{lemma}
    \label{lem: Two Sided Reduction}
    Let $(\Sigma_A,\sigma)$ be a two-sided subshift of finite type and let $\varphi\in\mathcal{F}_\theta$. Then there exist $\varphi^+,v\in\mathcal{F}_{\sqrt{\theta}}$ such that
    \begin{equation*}
        \varphi=\varphi^++v-v\circ\sigma,
    \end{equation*}
    with $\varphi^+(x)=\varphi^+(y)$ whenever $x_i=y_i$ for all $i\geq0$.
\end{lemma}
\begin{remark}
    In the above lemma we can regard $\varphi^+$ as a function on $\Sigma_A^+$, and $\varphi^+\in\mathcal{F}_{\sqrt{\theta}}^+$.
\end{remark}
\begin{remark}
    One can see by inspecting the proof that if $\|\varphi\|_\theta\leq L$, there exists $L'>0$ depending only on $L$ and $\theta$ such that $\|\varphi^+\|_{\sqrt{\theta}}\leq L'$.
\end{remark}

\subsection{Anosov Diffeomorphisms}
\label{sec: Anosov Diffeomorphisms}

Recall that a $C^1$-diffeomorphism $f\colon M\to M$ of a compact manifold $M$ is called an Anosov diffeomorphism if there exists a continuous $df$-invariant splitting
\begin{equation*}
    TM=E^s\oplus E^u
\end{equation*}
together with constants $C\ge1$, $0<\lambda<1$ such that for every $x\in M$ and $n\in\mathbb{N}$,
\begin{equation*}
    \|d_xf^n|_{E^s(x)}\|,\ \|d_xf^{-n}|_{E^u(x)}\|\leq C\lambda^n.
\end{equation*}
The bundles $E^s$ and $E^u$ are called the stable and unstable bundles respectively. The dynamics of $f$ are eventually contracting in the stable direction, and eventually expanding in the unstable direction; contraction and expansion start after $n$ iterates, where $n$ is the least integer such that $C\lambda^n<1$.

We can always change the Riemannian metric to a H\"older equivalent metric such that $C=1$, in which case we say that we have \emph{one-step contraction and expansion}. In this case, we say that the metric is \emph{adapted} to the Anosov diffeomorphism. From now on we will assume that our metric is adapted.

The stable and unstable subbundles uniquely integrate to $f$-invariant foliations which we denote by $\mathcal{W}^{s}$ and $\mathcal{W}^{u}$, respectively. The leaves of these stable and unstable foliations can be characterized as follows:
\begin{align*}
    W^s(x)&=\{y\in M\ |\ d(f^n(x),f^n(y))\rightarrow 0, n\rightarrow\infty \},\\
    W^u(x)&=\{y\in M\ |\ d(f^n(x),f^n(y))\rightarrow 0, n\rightarrow -\infty \}.
\end{align*}
The leaves of these stable and unstable foliations are called the \emph{stable and unstable manifolds}. They are as smooth as the diffeomorphism $f$; however, the foliations themselves are typically only H\"older continuous.
In particular, since the stable and unstable manifolds through a point $x$ are $C^{1+}$ immersed submanifolds of $M$, we have an induced Riemannian metric on each leaf. For two points $x\in M$ and $y\in W^s(x)$, we denote their distance within the leaf $W^s(x)$ by $d^s_x(x,y)$, and we similarly denote the metric on unstable leaves by $d^u_x$. 

Taking 
$\sigma \in \{s,u\}$ and $\varepsilon > 0$, let $W^\sigma_\varepsilon(x)$ be the connected component containing $x$ in $W^\sigma(x) \cap B_\varepsilon(x)$. Then there exists a uniform $\varepsilon>0$ such that these \emph{local stable and unstable manifolds} $W^\sigma_{loc}(x) = W^\sigma_{\varepsilon}(x)$ are embedded disks which depend H\"older continuously on $x$. 
Let $y\in W^s_{loc}(x)$. Then the stable holonomy map of $f$ from $x$ to $y$ is the map $H_{x,y}^s\colon W^u_{loc}(x)\rightarrow W^u_{loc}(y)$ which takes the intersection of $W^s_{loc}(z)$ with $W^u_{loc}(y)$ for $z\in W^u_{loc}(x)$, so that $H_{x,y}^s(x)=y$. Since the stable and unstable foliations are H\"older continuous, $H_{x,y}^s$ is $\kappa$-H\"older continuous for some $0<\kappa\leq1$.
\begin{prop}
\label{prop: Holder continuity of Holonomy}
   There exist $C>0$, $0<\kappa\le1$ such that for every $x\in M$ and every $y\in W^s_{loc}(x)$ the following holds: 
    \begin{enumerate}
        \item for every $z_1,z_2\in W^u_{loc}(x)$, $d(H_{x,y}^s(z_1),H_{x,y}^s(z_2))\leq Cd(z_1,z_2)^\kappa$
        \item for every $z_1,z_2\in W^u_{loc}(x)$, 
            \begin{equation}
            \label{eqn: Change in leaf distance under holonomy}
                |d^u_x(z_1,z_2)-d^u_y(H_{x,y}^s(z_1),H_{x,y}^s(z_2))|\leq Cd(x,y)^\kappa
            \end{equation}
        \item $\|H_{x,y}^s-\I\|_{C^0}\leq Cd(x,y)^\kappa$.
    \end{enumerate}
\end{prop}

\subsection{Conditional Measures}
\label{sec: Conditional Measures}

Throughout this section let $f\colon M\to M$ be a $C^{1+}$ transitive Anosov diffeomorphism on a compact manifold $M$. We begin by recalling the Rokhlin disintegration theorem and the basic properties of conditional measures. Then we review the local product structure for equilibrium states of H\"older potentials and record some properties that are likely well known to experts, but are often difficult to find concretely stated in the literature. 

To state the Rokhlin disintegration theorem, we first recall the definition of conditional measures and measurable partitions. Here we follow the notes of Viana \cite{Viana_Rokhlin}.  Let $Z$ be a compact metric space, $\mu$ a probability measure on $Z$, and $\mathcal{P}$ a partition of $Z$ into measurable subsets. Let $\pi\colon Z\to\mathcal{P}$ be the map that associates to each $z\in Z$ the atom $P\in\mathcal{P}$ that contains it. By definition, $Q$ is a measurable subset of $\mathcal{P}$ if and only if $\pi^{-1}(Q)$ is a measurable subset of $Z$. Let $\hat{\mu}$ be the pushforward of $\mu$ under $\pi$: $\hat{\mu}(Q):=\mu(\pi^{-1}(Q))$.
\begin{definition}
    A system of conditional measures of $\mu$ with respect to $\mathcal{P}$ is a family $\{\mu_P\}_{P\in\mathcal{P}}$ of probability measures on $Z$ such that
    \begin{enumerate}
        \item $\mu_P(P)=1$ for $\hat{\mu}$-a.e. $P\in\mathcal{P}$;
        \item Given any continuous $\psi\colon Z\to\mathbb{R}$, the function
        $\mathcal{P}\ni P\mapsto\int\psi\ d\mu_P$ is measurable and 
        \begin{equation*}
            \int\psi\ d\mu=\iint\psi\ d\mu_Pd\hat{\mu}(P).
        \end{equation*}
    \end{enumerate}
\end{definition}
We call the family $\{\mu_P\}_{P\in\mathcal{P}}$ the disintegration of $\mu$ with respect to $\mathcal{P}$. One can show that if $\{\mu_P\}_{P\in\mathcal{P}}$ and $\{\nu_P\}_{P\in\mathcal{P}}$ are two disintegrations of $\mu$ with respect to $\mathcal{P}$, then $\mu_P=\nu_P$ for $\hat{\mu}$-a.e. $P\in\mathcal{P}$.
We would like to have conditions on $\mathcal{P}$ that guarantee the existence of such a disintegration. For this we introduce the following.

\begin{definition}
    We call the partition $\mathcal{P}$ \emph{measurable} if there exists a countable collection of measurable subsets $\{E_n\}_{n=1}^\infty$ of $Z$ such that $\mathcal{P}=\{E_1,E_1^c\}\vee\{E_2,E_2^c\}\vee\cdots$ mod $0$. In other words, there exists a $\mu$-full measure subset $F\subset Z$ such that given any $P\in\mathcal{P}$, we may write
    \begin{equation*}
        P\cap F=E_1^*\cap E_2^*\cap\cdots,
    \end{equation*}
    where $E_j^*$ is either $E_j$ or $E_j^c$.
\end{definition}

\begin{theorem}[Rokhlin's Disintegration Theorem \cite{Rokhlin_1967}]
    \label{thm: Rokhlin}
    If $\mathcal{P}$ is a measurable partition, then there exists some system of conditional measures of $\mu$ relative to $\mathcal{P}$.
\end{theorem}

In our setting of interest, one would like to apply this to the partition $\mathcal{P}=\{W^u(x)\}_{x\in M}$ of $M$ into unstable manifolds. Unfortunately, this partition is not measurable, but we will see that there is a workaround. Recall that there exist constants $C_B,\varepsilon>0$ such that if $d(x,y)\leq\varepsilon$, then $W_{C_B\varepsilon}^s(x)\cap W^u_{C_B\varepsilon}(y)$ consists of a single point, which we denote by $[x,y]$.
Moreover, for every $x,y\in M$, $d(x,y)<\varepsilon$,
\begin{equation}
    \label{eqn: Bowen Bracket Estimate}
    d(x,[x,y])\leq C_{B}d(x,y),\ d(y,[x,y])\leq C_{B}d(x,y).
\end{equation}
\begin{definition}
    A set $R\subset M$ is a rectangle if it has diameter at most $\varepsilon>0$ and is closed under the bracket operation: For $x,y\in R$, $[x,y]\in R$.
\end{definition}

We will frequently use the fact that every point $x\in M$ is contained in rectangles of arbitrarily small diameter. To construct such a rectangle, let $V_x^\sigma\subset W^\sigma(x)$, $\sigma\in\{s,u\}$, be arbitrarily small discs in $W^\sigma(x)$ centered at $x$, and let $R=[V_x^u(x),V_x^s(x)]$.

Given a rectangle $R\subset M$ of positive $\mu_\varphi$ measure and a point $y\in R$, let $V^{u,R}_y:=W^u_\varepsilon(y)\cap R$ be the partition of $R$ into local unstable leaves, and let $\mu|_R$ denote the normalized restriction measure $\mu|_R(E)=\frac{\mu(R\cap E)}{\mu(R)}$. Then the partition $\{V^{u,R}_y\}_{y\in R}$ of $R$ is measurable with respect to $\mu|_R$. 
Note that the space of partition elements can be naturally parametrized by any stable manifold segment $V^{s,R}_x:=W^s_\varepsilon(x)\cap R$, and so we can identify the quotient measure $\hat{\mu}|_R$ with a measure $\mu^{s,R}_x$ on $V^{s,R}_x$. We similarly denote the conditional measure on $V^{u,R}_y$ by $\mu^{u,R}_y$.
The Rokhlin disintegration then gives
\begin{equation*}
    \mu|_R=\int\mu^{u,R}_{y}\ d\mu^{s,R}_{x}(y).
\end{equation*}
Note that the measures $\mu^{u,R}_y$ only exist for $\mu^{s,R}_x$-a.e. $y\in V^{s,R}_x$.

From now on, fix a H\"older potential $\varphi\in C^\alpha(M)$ with equilibrium state $\mu_\varphi$. Given a rectangle $R$, we denote the Rokhlin disintegration of $\mu_\varphi$ on $R$ by
\begin{equation}
\label{eqn: Rokhlin Dis for ES}
     \mu_\varphi|_R=\int\mu^{u,R}_{\varphi,y}\ d\mu^{s,R}_{\varphi,x}(y).
\end{equation}
Our goal is to extend the family of conditional measures in a canonical fashion to exist on $V^u_y$ for every $y\in V^{s,R}_x$. The key to doing so is local product structure. We introduce this following Climenhaga \cite{LocalProductClimenhaga}. Given a rectangle $R$, a point $x\in R$ and Borel measures $\nu^{s/u}$ on $V^{s/u,R}_x$, let $\nu^s\otimes\nu^u$ denote the pushforward of $\nu^s\times\nu^u$ under the bracket map: For any Borel subsets $A\subset V^{s,R}_x$ and $B\subset V^{u,R}_x$, 
$(\nu^s\otimes\nu^u)([B,A])=\nu^s(A)\nu^u(B)$, and then extended to a measure on $R$ by Carath\'eodory's extension theorem.
\begin{definition}
    A measure $\mu$ has local product structure with respect to $W^{s/u}$ if there exists $\varepsilon_1>0$ such that for every $x\in M$ and every rectangle $R\ni x$ with $\diam(R)<\varepsilon_1$, there are measures $\nu^{s/u}$ on $V^{s/u}_x$ such that $\mu|_R\ll\nu^s\otimes\nu^u$. We say in addition that $\mu$ has bounded densities if there exists $K\geq1$ such that for all $R$, the measures $\nu^{s/u}$ can be chosen so that the Radon-Nikodym derivative satisfies
    \begin{equation*}
        K^{-1}\leq \frac{d(\mu|_R)}{d(\nu^s\otimes\nu^u)}\leq K.
    \end{equation*}
\end{definition}

\begin{theorem}[cf. \cite{CallKiho2023}]
    \label{thm: Holder Local Product Structure}
    $\mu_\varphi$ has local product structure with bounded densities, and in fact the Radon-Nikodym derivative is H\"older continuous.
\end{theorem}
    In fact, we can write down an explicit formula for the Radon-Nikodym derivative and show that it is H\"older continuous, uniformly for $\|\varphi\|_\alpha\leq L$.

    Fix a rectangle $R$ and a point $x\in R$ such that $\mu_{\varphi,x}^{u,R}$ exists, and let $V^{s,R}_x$ be the support of the quotient measure $\mu_{\varphi,x}^{s,R}$. Our local product structure will be with respect to $\mu_{\varphi,x}^{u,R}$ and $\mu_{\varphi,x}^{s,R}$. For any other $y\in V^{s,R}_x$ for which $\mu_{\varphi,y}^{u,R}$ exists, let $H^s_{x,y}\colon V^{u,R}_x\to V^{u,R}_y$ be the stable holonomy map $H^s_{x,y}(z)=[z,y]$ (note of course that this is well-defined for any $x,y\in V^{s,R}_x$ regardless of whether the conditional measures exist). For $z\in V^{u,R}_x$, define
    \begin{equation}
    \label{eqn: Local Product Density1}
        \Omega^s_{x,y}(z)=\sum_{n=-\infty}^\infty\varphi(f^n(H^s_{x,y}(z)))-\varphi(f^n(z))-\varphi(f^n(y))+\varphi(f^n(x)).
    \end{equation}
    
    \begin{figure}
        \centering
\begin{tikzpicture}[scale=.75,
  x=0.85cm, y=0.85cm, font=\fontsize{10}{12}\selectfont, inner sep=2pt,
  small label/.style={font=\fontsize{9}{11}\selectfont},
  plaque/.style={draw=black!52, line width=0.65pt},
  point/.style={circle, fill=black, inner sep=0pt, minimum size=4pt},
  plaque label/.style={small label, text=black!73},
  stable label position/.style={right=3pt},
  declare function={
    chartx(\s,\u) = \s + 0.060*\u*(\u-2.25)*(1-0.09*\s);
    charty(\s,\u) = \u + 0.062*\s*(2.98-\s)*(1+0.045*\u);
  }
]
  
  \newcommand{\chartpoint}[2]{({chartx(#1,#2)},{charty(#1,#2)})}
  \newcommand{\chartarc}[4]{%
    -- plot[domain=#1:#2, variable=\t, samples=41]
         ({chartx(#3,#4)},{charty(#3,#4)})}
  \def\side{2.8}
  \def\leftedge{-0.82}
  \def\rightedge{3.92}
  \def\stablelabeledge{\rightedge}
  \def\bottomedge{-0.78}
  \def\topedge{3.61}

  \newcommand{\drawplaques}[4]{%
    \foreach \s/\basepoint/\offset in {0/{#2}/-7pt,\side/{#3}/7pt}{
      \draw[plaque] \chartpoint{\s}{\bottomedge}
        \chartarc{\bottomedge}{\topedge}{\s}{\t};
      \node[plaque label, below=3pt, xshift=\offset] at \chartpoint{\s}{\bottomedge}
        {$W^u(\basepoint)$};
    }
    \foreach \u/\basepoint in {0/{#2},\side/{#4}}{
      \draw[plaque] \chartpoint{\leftedge}{\u}
        \chartarc{\leftedge}{\rightedge}{\t}{\u};
      \node[plaque label, stable label position] at \chartpoint{\stablelabeledge}{\u}
        {$W^s(\basepoint)$};
    }
    \path \chartpoint{0}{0}         coordinate (#1-x);
    \path \chartpoint{\side}{0}     coordinate (#1-y);
    \path \chartpoint{0}{\side}     coordinate (#1-z);
    \path \chartpoint{\side}{\side} coordinate (#1-zy);
    \foreach \p in {x,y,z,zy} \node[point] at (#1-\p) {};
  }

  \drawplaques{source}{x}{y}{z}
  \node[below left=2pt]  at (source-x) {$x$};
  \node[below right=2pt] at (source-y) {$y$};
  \node[above left=2pt]  at (source-z) {$z$};
  \node[above left=3pt, small label] at (source-zy) {$H^s_{x,y}(z)$};

  \draw[-{Stealth[length=5pt]}, line width=0.75pt] (-1.15,1.20)
    -- node[midway,above=2pt] {$f^{-n}$} (-3.07,1.20);

  \begin{scope}[shift={(-10.10,0.50)}, xscale={1/0.58}, yscale={1/1.55},
                stable label position/.style={left=3pt}]
    \def\stablelabeledge{\leftedge}
    \drawplaques{backward}{f^{-n}(x)}{f^{-n}(y)}{f^{-n}(z)}
  \end{scope}
  \node[above left=3pt]  at (backward-x) {$f^{-n}(x)$};
  \node[above left=3pt]  at (backward-y) {$f^{-n}(y)$};
  \node[above left=2pt]  at (backward-z) {$f^{-n}(z)$};
  \node[above left=2pt, small label] at (backward-zy)
    {$f^{-n}\!\left(H^s_{x,y}(z)\right)$};

  \draw[-{Stealth[length=5pt]}, line width=0.75pt] (4.25,1.20)
    -- node[midway,above=2pt] {$f^n$} (6.17,1.20);

  \begin{scope}[shift={(7.58,-0.77)}, xscale=0.58, yscale=1.55]
    \drawplaques{image}{f^n(x)}{f^n(y)}{f^n(z)}
  \end{scope}
  \node[above left=2pt]  at (image-x) {$f^n(x)$};
  \node[above right=2pt] at (image-y) {$f^n(y)$};
  \node[above left=2pt]  at (image-z) {$f^n(z)$};
  \node[above right=2pt, small label] at (image-zy)
    {$f^n\!\left(H^s_{x,y}(z)\right)$};
\end{tikzpicture}
        \caption{The configuration of points defining $\Omega^s_{x,y}(z)$ ($n>0$).}
        \label{fig: Configuration for density sum}
    \end{figure}
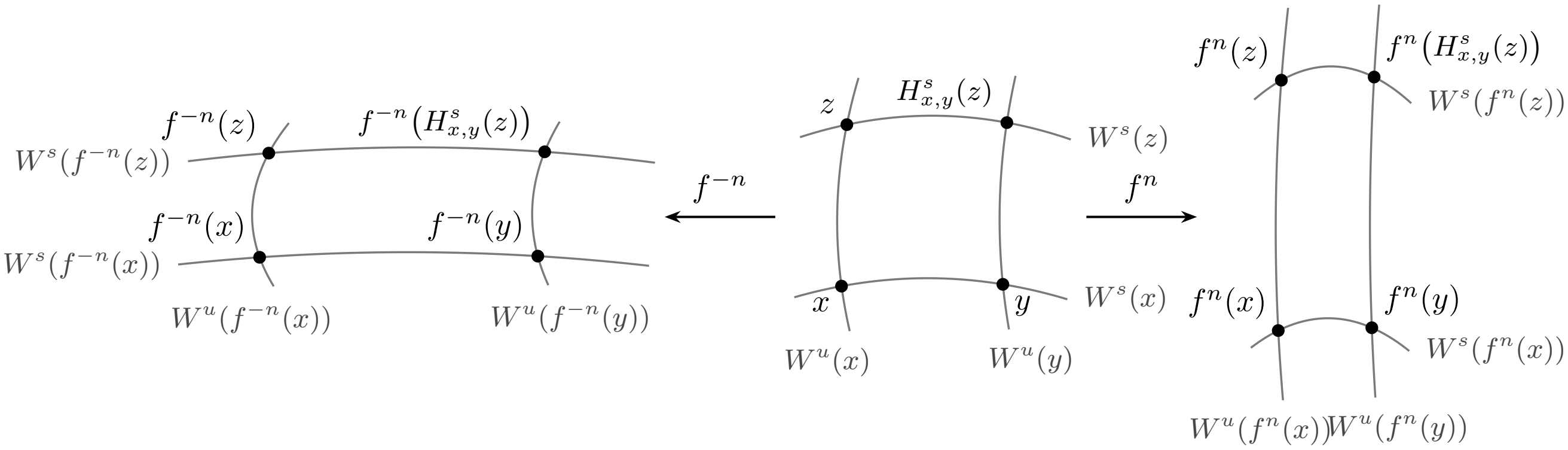
    Note that this expression is invariant under changing $\varphi$ by a coboundary. The sum is absolutely convergent: for $n\geq 0$ we pair $\varphi(f^n(H_{x,y}^s(z)))$ with $\varphi(f^n(z))$ and $\varphi(f^n(y))$ with $\varphi(f^n(x))$, whereas for $n<0$ we pair
     $\varphi(f^n(H_{x,y}^s(z)))$ with $\varphi(f^n(y))$ and $\varphi(f^n(z))$ with $\varphi(f^n(x))$ (see Figure \ref{fig: Configuration for density sum}).
    
\begin{lemma}[cf. \cite{Haydn1994,Leplaideur2000}]
    \label{lem: Abs Continuity of Conditionals}
    For $x,y\in V^{s,R}_x$ such that $\mu_{\varphi,x}^{u,R}$ and $\mu_{\varphi,y}^{u,R}$ exist, $(H_{x,y}^s)^*\mu_{\varphi,y}^{u,R}\ll\mu_{\varphi,x}^{u,R}$ and 
    \begin{equation}
    \label{eqn: Local Product Density2}
        \frac{d(H_{x,y}^s)^*\mu_{\varphi,y}^{u,R}}{d\mu_{\varphi,x}^{u,R}}(z)=\frac{e^{\Omega^s_{x,y}(z)}}{Z_x(y)},\ z\in V^{u,R}_x,
    \end{equation}
    where
    \begin{equation*}
        Z_x(y):=\int_{V^{u,R}_x} e^{\Omega^s_{x,y}(z)}\ d\mu_{\varphi,x}^{u,R}
    \end{equation*}
    is a normalization constant.
\end{lemma}

\begin{lemma}
    \label{lem: Holder Continuity of Density}
    The function $V_x^{s,R}\times V^{u,R}_x\to\mathbb{R}$, $(y,z)\mapsto\Omega^s_{x,y}(z)$ is $\beta_0$-H\"older continuous for some uniform $0<\beta_0<\alpha$.
\end{lemma}

The H\"older constant of $\Omega^s_{x,\cdot}(\cdot)$ does not depend on the point $x$; it only depends on $f$, $\|\varphi\|_{C^\alpha}$, and the diameters of $V_x^{u,R}$ and $V_x^{s,R}$. This leads us to the following.
\begin{cor}
    $Z_x(\cdot)\colon V^{s,R}_x\to (0,\infty)$ is $\beta_0$-H\"older, uniformly in $x$.
\end{cor}

Lemma \ref{lem: Holder Continuity of Density} also serves to show that $|\Omega^s_{x,y}(z)|\leq C$ uniformly, which implies that there exists $C\geq1$ such that $C^{-1}\leq Z_x(y)\leq C$ for every $y\in V^{s,R}_x$. 
The density in Theorem \ref{thm: Holder Local Product Structure} $\rho_x\colon R\to(0,\infty)$ is then given by 
\begin{equation*}
    \rho_x([z,y])=\frac{e^{\Omega^s_{x,y}(z)}}{Z_x(y)}.
\end{equation*}
Note that for any $p\in R$, $[x,p]\in V_x^{s,R}$, $[p,x]\in V_x^{u,R}$, and $p=[[p,x],[x,p]]$, so $\rho_x(p)$ is well-defined. The preceding lemmas show that $\rho_x$ is H\"older continuous and satisfies $C^{-1}\leq\rho_x\leq C$ for some $C\geq1$.

We next show that this allows us to extend the Rokhlin disintegration to all plaques $V_y^{u,R}$. Suppose that $\mu_{\varphi,x}^{u,R}$ is defined. Then for any $y\in V^{s,R}_x$, we define a probability measure $\Tilde{\mu}_{\varphi,y}^{u,R}$ on $V^{u,R}_y$ by
\begin{equation*}
    \Tilde{\mu}_{\varphi,y}^{u,R}:=(H_{x,y}^s)_*\left(\frac{e^{\Omega^s_{x,y}(z)}}{Z_x(y)}\mu_{\varphi,x}^{u,R}\right).
\end{equation*}
Explicitly, if $A\subset V^{u,R}_y$ is Borel, then
\begin{equation*}
    \Tilde{\mu}_{\varphi,y}^{u,R}(A):=\frac{1}{Z_x(y)}\int_{V^{u,R}_x}\mathbbm{1}_A([z,y])e^{\Omega^s_{x,y}(z)}\ d\mu_{\varphi,x}^{u,R}(z).
\end{equation*}
For every $y\in V^{s,R}_x$ for which $\mu_{\varphi,y}^{u,R}$ already exists, we see from Lemma \ref{lem: Abs Continuity of Conditionals} that $\Tilde{\mu}_{\varphi,y}^{u,R}=\mu_{\varphi,y}^{u,R}$, and so
\begin{equation*}
    \mu_\varphi|_R=\int_{V^{s,R}_x}\Tilde{\mu}_{\varphi,y}^{u,R}\ d\mu^{s,R}_{\varphi,x}.
\end{equation*}
Thus $\{\Tilde{\mu}_{\varphi,y}^{u,R}\}_{y\in V^{s,R}_x}$ is a Rokhlin disintegration defined on every unstable plaque of $R$. We remark that one can always trivially extend a disintegration to every plaque, as redefining a disintegration on a $\mu_{\varphi,x}^{s,R}$-null set does not change the measure, but the above extension is the only \emph{H\"older} extension, in the sense of Lemma \ref{lem: Abs Continuity of Conditionals}. Together with almost everywhere uniqueness of disintegrations, this gives us a genuinely unique H\"older disintegration.

Suppose $R_1$ and $R_2$ are two open rectangles and $x\in R_1\cap R_2$. Let $V^{u,R_1\cap R_2}_x:=V_x^{u,R_1}\cap V_{x}^{u,R_2}$. We restrict the measures $\mu_{\varphi,x}^{u,R_i}$ (which we assume to exist for every unstable plaque in each rectangle) on $V_x^{u,R_i}$ to their common domain $V^{u,R_1\cap R_2}_x$. Since the rectangles $R_1$ and $R_2$ may have different measure with respect to $\mu$, we do not expect the measures $\mu_{\varphi,x}^{u,R_i}|_{V^{u,R_1\cap R_2}_x}$ to be equal. However, the measures only differ up to normalization:
\begin{lemma}
    \label{lem: Uniqueness of Conditional Measures on Overlaps}
    The measures $\mu_{\varphi,x}^{u,R_i}|_{V^{u,R_1\cap R_2}_x}$ are equal up to a normalization constant: there exists $c>0$ such that $\mu_{\varphi,x}^{u,R_1}|_{V^{u,R_1\cap R_2}_x}=c\cdot\mu_{\varphi,x}^{u,R_2}|_{V^{u,R_1\cap R_2}_x}$.
\end{lemma}

We now fix a sufficiently small $r>0$, and for $x\in M$, let 
\begin{equation}
    \label{eqn: Unstable Disc}
    U_r(x):=\{z\in W^u(x)\ |\ d^u_x(x,z)< r\}
\end{equation}
be the embedded unstable disc of radius $r$, relative to the induced metric. Given a measure $\mu$ on a space $X$, we let $[\mu]$ denote the projective class of $\mu$, i.e. the equivalence class $\mu\sim\nu$ if $\mu=c\cdot\nu$ for some $c>0$. Lemma \ref{lem: Uniqueness of Conditional Measures on Overlaps} has the following corollary.
\begin{cor}
    There exists a unique well-defined projective family of conditional measures $[\mu_{\varphi,x}^u]$ of $\mu_\varphi$ on $U_r(x)$ for every $x\in M$.
\end{cor}

From now on suppose that our Riemannian metric is adapted to $f$ so that we have one-step expansion and contraction. Then for every $x\in M$, we have $f^{-1}(U_r(f(x)))\subset U_r(x)$. 
Our next lemma tells us that our projective family $[\mu_{\varphi,x}^u]$ is invariant under the dynamics.
\begin{lemma}
    $\left(f_*[\mu_{\varphi,x}^u]\right)\big|_{U_r(f(x))}=[\mu_{\varphi,f(x)}^u]$.
\end{lemma}

\subsection{Gibbs Measures}
\label{sec: Gibbs Measures}

The proofs of Theorems \ref{thm: Anosov Wasserstein} and \ref{thm: Main Theorem} rely on the fact that the equilibrium states we consider satisfy the Gibbs property. For $\varepsilon>0,\ n\in\mathbb{N}$, and $x\in M$, the $(n,\varepsilon)$-Bowen ball centered at $x$ is the set $B_n(x,\varepsilon):=\{y\in M\ |\ d(f^k(x),f^k(y))<\varepsilon\ \text{for}\ 0\le k<n\}$.

\begin{definition}
    \label{lem: Gibbs Measures}
    Let $f\colon X\to X$ be a continuous mapping of a metric space, let $\mu$ be an $f$-invariant measure, and let $\phi\colon X\to\mathbb{R}$ be continuous. We say that $\mu$ is a $\phi$-Gibbs measure if there exists $P\in\mathbb{R}$ such that for every sufficiently small $\varepsilon>0$, there is $C_\varepsilon\ge 1$ such that
    \begin{equation}
        \label{eqn: Abstract Gibbs Property}
        C_\varepsilon^{-1}e^{S_n\phi(x)-nP}\leq\mu(B_n(x,\varepsilon))\le C_\varepsilon e^{S_n\phi(x)-nP},
    \end{equation}
    for every $x\in X$ and $n\ge1$.
\end{definition}

\begin{prop}
    \label{prop: Anosov Gibbs}
    Let $f\colon M\to M$ be a $C^{1+}$ transitive Anosov diffeomorphism, fix $L>0$, and let $\varphi\in C^\alpha(M)$ be such that $\|\varphi\|_{C^\alpha}\le L$. Then the equilibrium state $\mu_\varphi$ is a $\varphi$-Gibbs measure: 
    for every sufficiently small $\varepsilon>0$, there is $C_{L,\varepsilon}\ge1$ depending only on $\varepsilon,L>0$ such that
    \begin{equation}
        \label{eqn: Anosov Gibbs Property}
        C_{L,\varepsilon}^{-1}e^{S_n\varphi(x)-nP(\varphi)}\leq\mu_\varphi(B_n(x,\varepsilon))\le C_{L,\varepsilon} e^{S_n\varphi(x)-nP(\varphi)},
    \end{equation}
    for every $x\in M$ and $n\ge1$.
\end{prop}
The only part of Proposition \ref{prop: Anosov Gibbs} that is not standard is uniform boundedness of the constant $C_{L,\varepsilon}$ for different potentials in the same bounded H\"older class. This follows by a close inspection of the usual proof of the Gibbs property, see for instance \cite[Lemma 5]{Bowen_1974}.

We will also need a leafwise version of the Gibbs property with respect to the conditional measures $\mu_{\varphi,x}^{u,R}$ on a rectangle $R$. For $0<\varepsilon<r$, define the unstable Bowen ball
\begin{equation*}
    B^u_n(x,\varepsilon):=\{z\in U_r(x)\ |\ d^u_{f^k(x)}(f^k(x),f^k(z))<\varepsilon\ \text{for}\ 0\le k<n\}.
\end{equation*}
Note that $B^u_1(x,r)=U_r(x)$.
The following can be deduced from the usual Gibbs property and the local product structure of $\mu_\varphi$: 

\begin{prop}
    \label{prop: Unstable Gibbs}
    Let $f\colon M\to M$ be a $C^{1+}$ transitive Anosov diffeomorphism, fix $L,r_0>0$ and let $\varphi\in C^\alpha(M)$ be such that $\|\varphi\|_{C^\alpha}\le L$. 
    Let $R$ be a sufficiently small rectangle such that every unstable plaque contains an unstable disc of radius $r_0$, and for $x\in R$ let $\mu_{\varphi,x}^{u,R}$ be the conditional measures on $V_x^{u,R}$, normalized to be probability measures. Then for every sufficiently small $\varepsilon>0$, there exists $C_{L,\varepsilon}\ge1$ depending only on $\varepsilon,L>0$ such that
    \begin{equation}
        \label{eqn: Unstable Gibbs Property}
        C_{L,\varepsilon}^{-1}e^{S_n\varphi(x)-nP(\varphi)}\leq\mu_{\varphi,x}^{u,R}(B^u_n(x,\varepsilon))\le C_{L,\varepsilon} e^{S_n\varphi(x)-nP(\varphi)},
    \end{equation}
    for every $x\in R$ and every $n\ge1$.
\end{prop}

The same result holds for subshifts of finite type; however, instead of Bowen balls, we state it in terms of cylinder sets.

\begin{prop}
    \label{prop: SFT Gibbs Property}
    Let $\sigma\colon \Sigma_A^+\to\Sigma_A^+$ be a mixing subshift of finite type, fix $0<\theta<1$, and let $\varphi\in\mathcal{F}_\theta^+$. Then the equilibrium state $\mu_\varphi$ is a $\varphi$-Gibbs measure: there exists $K\geq 1$ such that
    \begin{equation}
        \label{eqn: SFT Gibbs}
        K^{-1}e^{S_n\varphi(x)-nP(\varphi)}\leq\mu_\varphi([x^{(n)}])\le K e^{S_n\varphi(x)-nP(\varphi)},
    \end{equation}
     for every $x\in\Sigma_A^+$ and every $n\geq 1$. 
\end{prop}
In fact, the constant $K$ depends only on $\theta$ and the norm $\|\varphi\|_\theta$.

\section{Proof of Theorem \ref{thm: Main Theorem}}
\label{sec: Proof of Subshift Theorem}
\begin{proof}[Proof of Theorem \ref{thm: Main Theorem}]
We begin by fixing $L>0$ and $0<\theta<1$ and Lipschitz functions $\varphi_1,\varphi_2\in\mathcal{F}_\theta^+$ such that $\|\varphi_1\|_{\theta},\|\varphi_2\|_{\theta}\leq L$. There exist unique equilibrium states $\mu_{\varphi_1}$ and $\mu_{\varphi_2}$ for $\varphi_1$ and $\varphi_2$, respectively. We let $\varepsilon:=W_{\theta}(\mu_{\varphi_1},\mu_{\varphi_2})$ denote the Wasserstein distance with respect to $\mathcal{F}_\theta^+$ functions. We can assume that $\varepsilon>0$, or else, by Theorem \ref{thm: Bowen ES}, there is nothing to prove.

Consider the transfer operators associated to $\varphi_i$, $i=1,2$, $\mathcal{L}_{\varphi_i}\colon\mathcal{F}_\theta^+\to\mathcal{F}_\theta^+$.
By the Ruelle-Perron-Frobenius Theorem \ref{thm: RPF}, $e^{P(\varphi_i)}$ is the unique simple maximal eigenvalue of $\mathcal{L}_{\varphi_i}$ and $\mathcal{L}^*_{\varphi_i}$ , which corresponds to a positive $h_i\in\mathcal{F}_\theta^+$ such that $\mathcal{L}_{\varphi_i}h_i=e^{P(\varphi_i)}h_i$, and a probability measure $\nu_{\varphi_i}$ such that $\mathcal{L}^*_{\varphi_i}\nu_{\varphi_i}=e^{P(\varphi_i)}\nu_{\varphi_i}$. We assume that $h_i$ is normalized so that $\int h_i\ d\nu_{\varphi_i}=1$. We then define the normalized potentials to be 
\begin{equation}
    \label{eqn: Normalized potential}
    \Bar{\varphi}_i=\varphi_i-\log(h_i)\circ\sigma+\log(h_i)-P(\varphi_i).
\end{equation}
The transfer operator associated to the normalized potential, as the name suggests, is normalized,
\begin{equation}
\label{eqn: g-function}
    \mathcal{L}_{\Bar{\varphi}_i}1(x)=\sum_{\sigma(y)=x}e^{\Bar{\varphi}_i(y)}=1,
\end{equation}
and $\mathcal{L}_{\Bar{\varphi}_i}^*\mu_{\varphi_i}=\mu_{\varphi_i}$, where $\mathcal{L}_{\Bar{\varphi}_i}^*$ is the adjoint operator. 
By definition of the norm $\|\cdot\|_{\mathcal{F}_\theta^+/{\sim}}$, we have
\begin{equation*}
    \|\Bar{\varphi}_1-\Bar{\varphi}_2\|_{\mathcal{F}_\theta^+/{\sim}}=\|\varphi_1-\varphi_2\|_{\mathcal{F}_\theta^+/{\sim}}.
\end{equation*}
In fact, we will prove Theorem \ref{thm: Main Theorem} by estimating $\|\Bar{\varphi}_1-\Bar{\varphi}_2\|_{C^0}$.
A key first step is bounding the $d_\theta$-Lipschitz norm of $\Bar{\varphi}_i$ in terms of $\|\varphi_i\|_\theta$.
\begin{lemma}
\label{lem: Lipschitz Bound on Normalized Potential}
    If $\|\varphi_i\|_\theta\leq L$, then there exists $D_0>0$ depending only on $L,\theta,$ and the underlying subshift such that $\|\Bar{\varphi}_i\|_\theta\leq D_0$.
\end{lemma}
\begin{proof}
    Note that $\|\log(h_i)\circ\sigma\|_\theta\leq\theta^{-1}\|\log(h_i)\|_\theta$, so
    $\|\Bar{\varphi}_i\|_\theta\leq\|\varphi_i\|_\theta+(1+\theta^{-1})\|\log(h_i)\|_\theta+|P(\varphi_i)|$. For the pressure term we have the crude bound
    \begin{equation*}
        |P(\varphi_i)|\leq h_{\mu_{\varphi_i}}(\sigma)+\int|\varphi_i|\ d\mu_{\varphi_i}\leq h_{top}(\sigma)+L,
    \end{equation*}
    where $h_{top}(\sigma)>0$ is the topological entropy of $\sigma\colon\Sigma^+\to\Sigma^+$. It remains to bound $\|\log(h_i)\|_\theta$.

    By the Ruelle-Perron-Frobenius theorem, we have that $h_i$ is given by
    \begin{equation*}
        h_i(x)=\lim_{n\to\infty}e^{-P(\varphi_i)n}\mathcal{L}_{\varphi_i}^n1(x)=\lim_{n\to\infty}e^{-P(\varphi_i)n}\sum_{|[a^{(n)}]|=n}e^{S_n\varphi_i\circ\sigma_{[a^{(n)}]}^{-n}(x)},
    \end{equation*}
    where the sum ranges over all $n$-cylinders, and $\sigma_{[a^{(n)}]}^{-n}\colon X_{a_{n-1}}\to[a^{(n)}]$ is the inverse branch of $\sigma^n$ given by 
    $\sigma_{[a^{(n)}]}^{-n}\left((x_0,x_1,\cdots)\right)=(a_0,a_1\cdots,a_{n-1},x_0,x_1,\cdots)$. Note that each inverse branch contracts the $d_\theta$-metric by a factor of $\theta^n$.
    Now fix an arbitrary $x\in\Sigma_A^+$ and take any $y\in\Sigma_A^+$ such that $d_\theta(x,y)\leq\theta$, or equivalently, $x_0=y_0$. Since the domain of inverse branches is determined by the first symbol, $x$ and $y$ are in the domains of the same inverse branches. It therefore makes sense to compute
    \begin{align*}
        \left|S_n\varphi_i\circ\sigma_{[a^{(n)}]}^{-n}(x)-S_n\varphi_i\circ\sigma_{[a^{(n)}]}^{-n}(y)\right|&\leq\sum_{j=0}^{n-1}\left|\varphi_i\circ\sigma^j\circ\sigma_{[a^{(n)}]}^{-n}(x)-\varphi_i\circ\sigma^j\circ\sigma_{[a^{(n)}]}^{-n}(y)\right|\\
        &\leq|\varphi_i|_\theta d_\theta(x,y)\sum_{j=0}^{n-1}\theta^{n-j}\\
        &\leq\frac{|\varphi_i|_\theta}{1-\theta}\cdot d_\theta(x,y)\\
        &\leq\frac{L}{1-\theta}\cdot d_\theta(x,y).
    \end{align*}
    This translates into a distortion estimate on the inverse branches (where we let $L_\theta:=\frac{L}{1-\theta}$)
    \begin{equation}
        \label{eqn: Inverse Branch Distortion}
        e^{-L_\theta d_\theta(x,y)}e^{S_n\varphi_i\circ\sigma_{[a^{(n)}]}^{-n}(y)}\leq e^{S_n\varphi_i\circ\sigma_{[a^{(n)}]}^{-n}(x)}\leq e^{L_\theta d_\theta(x,y)}e^{S_n\varphi_i\circ\sigma_{[a^{(n)}]}^{-n}(y)},
    \end{equation}
    and adding over all inverse branches yields
    \begin{equation}
    \label{eqn: Distortion Estimate over sum of Inverse Branches}
        e^{-L_\theta d_\theta(x,y)}\mathcal{L}_{\varphi_i}^n1(y)\leq\mathcal{L}_{\varphi_i}^n1(x)\leq e^{L_\theta d_\theta(x,y)}\mathcal{L}_{\varphi_i}^n1(y).
    \end{equation}
    Dividing both sides by $\mathcal{L}_{\varphi_i}^n1(y)$ and taking the limit as $n$ goes to infinity gives us the following distortion estimate of the eigenfunction:
    \begin{equation}
        \label{eqn: Distortion Estimate for Eigenfunction}
        e^{-L_\theta d_\theta(x,y)}\leq\frac{h_i(x)}{h_i(y)}\leq e^{L_\theta d_\theta(x,y)}.
    \end{equation}
    Thus $\sup_{[x_0]}h_i\leq e^{\theta L_\theta}\inf_{[x_0]}h_i$. We also know that since $\int h_i\ d\nu_{\varphi_i}=1$, $\inf_yh_i(y)\leq1$, where here the infimum is taken over all of $\Sigma_A^+$. 
    We will show that there exists a constant $\Lambda\geq1$ such that for any two $1$-cylinders $[a]$ and $[b]$, we have $\inf_{[a]}h_i\leq\Lambda\inf_{[b]}h_i$. Since the transition matrix $A$ is irreducible and aperiodic, $(\Sigma_A^+,\sigma)$ is topologically mixing, so there exists $N_A\in\mathbb{N}$, depending only on $A$, such that for every $x\in [a]$, there is at least one element $y_b\in[b]$ such that $\sigma^{N_A}(y_b)=x$. Then, since $\mathcal{L}_{\varphi_i}h_i=e^{P(\varphi_i)}h_i$ and $h_i>0$, we have for every $x\in[a]$
    \begin{equation*}
        h_i(x)=e^{-N_AP(\varphi_i)}\mathcal{L}_{\varphi_i}^{N_A}h_i(x)=\sum_{\sigma^{N_A}(y)=x}e^{S_{N_A}\varphi_i(y)-N_AP(\varphi_i)}h_i(y)\geq e^{S_{N_A}\varphi_i(y_b(x))-N_AP(\varphi_i)}h_i(y_b(x)),
    \end{equation*}
    where $y_b(x)\in[b]$ is any choice of point such that $\sigma^{N_A}(y_b(x))=x$. Taking the infimum over $x\in[a]$ gives
    \begin{equation}
    \label{eqn: Inf bound between cylinders1}
        \inf_{x\in[a]}h_i(y_b(x))\leq e^{N_A\|\varphi_i\|_\theta+N_A|P(\varphi_i)|}\inf_{x\in[a]}h_i(x)\leq e^{N_A(2L+h_{top}(\sigma))}\inf_{x\in[a]}h_i(x).
    \end{equation}
    Since $y_b(x)\in[b]$ for every $x\in[a]$, the left side of \eqref{eqn: Inf bound between cylinders1} is greater than the infimum over $[b]$. Letting $\Lambda:=e^{N_A(2L+h_{top}(\sigma))}$, we get
    \begin{equation}
    \label{eqn: Inf bound between cylinders2}
        \inf_{y\in[b]}h_i(y)\leq\Lambda\inf_{x\in[a]}h_i(x).
    \end{equation}
    Since the cylinders $[a]$ and $[b]$ were arbitrary, let $[b]$ be such that $\sup_{[b]}h_i=|h_i|_0$ and let $[a]$ be such that $\inf_{[a]}h_i=\inf h_i\leq1$. Then combining \eqref{eqn: Distortion Estimate for Eigenfunction} and \eqref{eqn: Inf bound between cylinders2} yields
    \begin{equation}
    \label{eqn: Sup bound on Eigenfunction}
        |h_i|_0=\sup_{[b]}h_i\leq e^{\theta L_\theta}\inf_{[b]}h_i\leq\Lambda e^{\theta L_\theta}\inf_{[a]}h_i\leq \Lambda e^{\theta L_\theta}.
    \end{equation}

    Since $\inf h_i\leq1\leq\sup h_i$, we immediately get
    \begin{equation}
        \label{eqn: Lower Bound on Density}
        \inf h_i\geq (\Lambda e^{\theta L_\theta})^{-1}|h_i|_{C^0}\geq (\Lambda e^{\theta L_\theta})^{-1}.
    \end{equation}
    
    Furthermore, taking logarithms directly in \eqref{eqn: Distortion Estimate for Eigenfunction} gives the Lipschitz bound 
    \begin{equation}
    \label{eqn: Lip Bound of Log Eigenfunction 1}
        \sup_{x\neq y, d_\theta(x,y)\leq\theta}\frac{|\log(h_i(x))-\log(h_i(y))|}{d_\theta(x,y)}\leq L_\theta,
    \end{equation}
    and if $d_\theta(x,y)=1$, we have
    \begin{equation}
    \label{eqn: Lip Bound of Log Eigenfunction 2}
        \sup_{x\neq y, d_\theta(x,y)=1}\frac{|\log(h_i(x))-\log(h_i(y))|}{d_\theta(x,y)}\leq 2|\log(h_i)|_0\leq 2\log(\Lambda e^{\theta L_\theta})
    \end{equation}
    Together \eqref{eqn: Lip Bound of Log Eigenfunction 1} and \eqref{eqn: Lip Bound of Log Eigenfunction 2} give us $|\log(h_i)|_\theta\leq\max\{L_\theta,2\log(\Lambda e^{\theta L_\theta})\}$, so together with \eqref{eqn: Lower Bound on Density} we have
    \begin{equation*}
        \label{eqn: Lip Norm of Log Eigenfunction}
        \|\log(h_i)\|_\theta\leq \log(\Lambda e^{\theta L_\theta})+\max\{L_\theta,2\log(\Lambda e^{\theta L_\theta})\}.
    \end{equation*}

    It follows that
    \begin{align*}
        \|\Bar{\varphi}_i\|_\theta&\leq\|\varphi_i\|_\theta+(1+\theta^{-1})\|\log(h_i)\|_\theta+|P(\varphi_i)|\\
        &\leq2L+h_{top}(\sigma)+(1+\theta^{-1})\left(\log(\Lambda e^{\theta L_\theta})+\max\{L_\theta,2\log(\Lambda e^{\theta L_\theta})\}\right):=D_0,
    \end{align*}
    as desired.
\end{proof}

The function $\Bar{\varphi}_i$ has the important property that it describes how the measure $\mu_{\varphi_i}$ transforms under inverse branches:
\begin{prop}
\label{prop: Jacobian of Inverse Branches}
    Let $[a]$ be any $1$-cylinder and let $\sigma^{-1}_{[a]}\colon X_a\to[a]$ be the corresponding inverse branch, where $X_a=\{x\in\Sigma_A^+\ |\ A(a,x_0)=1\}$ is the domain of $\sigma^{-1}_{[a]}$. Then
    \begin{equation}
        \label{eqn: Jacobian of Inverse Branches}
        \frac{d\left(\mu_{\varphi_i}|_{[a]}\right)}{d\left(\left(\sigma^{-1}_{[a]}\right)_*\left(\mu_{\varphi_i}|_{X_a}\right)\right)}=e^{\Bar{\varphi}_i},
    \end{equation}
    
\end{prop}
\begin{remark}
    This proposition gives us another way of expressing the normalized potential; namely, 
    \begin{equation}
        \label{eqn: Potential In terms of Jacobian}
        \Bar{\varphi}_i=\log\left( \frac{d\left(\mu_{\varphi_i}|_{[a]}\right)}{d\left(\left(\sigma^{-1}_{[a]}\right)_*\left(\mu_{\varphi_i}|_{X_a}\right)\right)}\right).
    \end{equation}
    The importance of \eqref{eqn: Potential In terms of Jacobian} is that it expresses the normalized potential in terms of the equilibrium state. In particular, if we are only given equilibrium states $\mu_i$, $i=1,2$ and not the potentials that generate them, we are still able to produce the normalized potentials using \eqref{eqn: Potential In terms of Jacobian}.
\end{remark}
\begin{proof}
    The proof proceeds by a straightforward calculation, using that $\mathcal{L}_{\Bar{\varphi}_i}^*\mu_{\varphi_i}=\mu_{\varphi_i}$. Take any $k\in\mathcal{F}_\theta^+$ and integrate over $[a]$:
    \begin{align*}
        \int k\ d\mu_{\varphi_i}|_{[a]}&=\int_{[a]}k\ d\mu_{\varphi_i}=\int_{[a]}k\ d\left(\mathcal{L}_{\Bar{\varphi}_i}^*\mu_{\varphi_i}\right)=\int\mathcal{L}_{\Bar{\varphi}_i}(k\cdot\chi_{[a]})(x)\ d\mu_{\varphi_i}(x)\\
        &=\int\sum_{\sigma(y)=x}e^{\Bar{\varphi}_i(y)}k(y)\chi_{[a]}(y)\ d\mu_{\varphi_i}(x)=\int_{X_a}\sum_{\sigma(y)=x}e^{\Bar{\varphi}_i(y)}k(y)\chi_{[a]}(y)\ d\mu_{\varphi_i}(x)\\
        &=\int_{X_a} e^{\Bar{\varphi}_i(\sigma^{-1}_{[a]}(x))}k(\sigma^{-1}_{[a]}(x))\ d\mu_{\varphi_i},
    \end{align*}
where in the last equality the characteristic function $\chi_{[a]}$ kills all inverse branches except for the one corresponding to $[a]$. This is precisely \eqref{eqn: Jacobian of Inverse Branches} in integral form, which we rewrite in the following convenient form:
    \begin{equation}
        \label{eqn: Integral Form of Jacobian}
        \int_{[a]}k\ d\mu_{\varphi_i}=\int_{X_a} e^{\Bar{\varphi}_i\circ\sigma^{-1}_{[a]}}\cdot k\circ\sigma^{-1}_{[a]} \ d\mu_{\varphi_i}.
    \end{equation}
\end{proof}

Now let $[a^{(n+1)}]=[a_0,a_1,\cdots,a_n]$ be an arbitrary $(n+1)$-cylinder, where $n$ will be chosen later, and let $[a_0]$ be the $1$-cylinder corresponding to the first symbol of $[a^{(n+1)}]$. Consider the function $k=e^{-\Bar{\varphi}_2}\chi_{[a^{(n+1)}]}$. Using \eqref{eqn: Integral Form of Jacobian} for the measure $\mu_{\varphi_2}$ we get
\begin{align}
\label{eqn: Test Function against measure 2}
    \nonumber\int k\ d\mu_{\varphi_2}&=\int e^{-\Bar{\varphi}_2}\chi_{[a^{(n+1)}]}\ d\mu_{\varphi_2}=\int_{[a_0]}e^{-\Bar{\varphi}_2}\chi_{[a^{(n+1)}]}\ d\mu_{\varphi_2}\\
    &=\int_{X_{a_0}} e^{\Bar{\varphi}_2\circ\sigma^{-1}_{[a_0]}}e^{-\Bar{\varphi}_2\circ\sigma^{-1}_{[a_0]}}\chi_{[a^{(n+1)}]}\circ\sigma^{-1}_{[a_0]}\ d\mu_{\varphi_2}
    =\mu_{\varphi_2}(\sigma([a^{(n+1)}])).
\end{align}
The second equality follows since $[a^{(n+1)}]\subset[a_0]$, and the last equality follows since $\chi_{[a^{(n+1)}]}\circ\sigma^{-1}_{[a_0]}=\chi_{\sigma([a^{(n+1)}])}$ and $\sigma([a^{(n+1)}])\subset X_{a_0}$.

We perform a similar computation integrating $k$ against $\mu_{\varphi_1}$:
\begin{align}
    \label{eqn: Test Function against measure 1}
    \nonumber\int k\ d\mu_{\varphi_1}&=\int e^{-\Bar{\varphi}_2}\chi_{[a^{(n+1)}]}\ d\mu_{\varphi_1}=\int_{[a_0]}e^{-\Bar{\varphi}_2}\chi_{[a^{(n+1)}]} \ d\mu_{\varphi_1}\\
    &=\int_{X_{a_0}} e^{\Bar{\varphi}_1\circ\sigma^{-1}_{[a_0]}}\cdot\left(e^{-\Bar{\varphi}_2}\chi_{[a^{(n+1)}]}\right)\circ\sigma^{-1}_{[a_0]}\ d\mu_{\varphi_1}=\int_{\sigma([a^{(n+1)}])}e^{(\Bar{\varphi}_1-\Bar{\varphi}_2)\circ\sigma^{-1}_{[a_0]}}\ d\mu_{\varphi_1}.
\end{align}
Furthermore, by Lemmas \ref{lem: Lipschitz bound on Cylinder Set} and \ref{lem: Lipschitz Bound on Normalized Potential} we have
\begin{equation}
    \label{eqn: Lipschitz Bound on Test Function}
    |k|_\theta\leq\theta^{-n}\|e^{-\Bar{\varphi}_2}\|_\theta\leq \theta^{-n}\left(e^{D_0}+D_0e^{D_0}\right)=D_1\theta^{-n},
\end{equation}
where $D_1:=(D_0+1)e^{D_0}$. By our hypothesis, we have
\begin{equation*}
    \left|\int k\ d\mu_{\varphi_1}-\int k\ d\mu_{\varphi_2}\right|\leq|k|_\theta\varepsilon,
\end{equation*}
and for our choice of $k$, using \eqref{eqn: Test Function against measure 2}, \eqref{eqn: Test Function against measure 1}, and \eqref{eqn: Lipschitz Bound on Test Function}, this yields
\begin{equation*}
    \left|\int_{\sigma([a^{(n+1)}])}e^{(\Bar{\varphi}_1-\Bar{\varphi}_2)\circ\sigma^{-1}_{[a_0]}}\ d\mu_{\varphi_1}-\mu_{\varphi_2}(\sigma([a^{(n+1)}]))\right|\leq D_1\theta^{-n}\varepsilon,
\end{equation*}
or
\begin{equation}
    \label{eqn: Average Bound over Cylinders}
    \int_{\sigma([a^{(n+1)}])}e^{(\Bar{\varphi}_1-\Bar{\varphi}_2)\circ\sigma^{-1}_{[a_0]}}\ d\mu_{\varphi_1}\leq \mu_{\varphi_2}(\sigma([a^{(n+1)}]))+ D_1\theta^{-n}\varepsilon.
\end{equation}
We want to convert \eqref{eqn: Average Bound over Cylinders} into a pointwise bound for $f(x):=e^{(\Bar{\varphi}_1-\Bar{\varphi}_2)(x)}$. By Lemma \ref{lem: Lipschitz Bound on Normalized Potential}, there exists $D_2>0$ depending only on $L,\theta$ and the underlying dynamics so that $|f\circ\sigma^{-1}_{[a_0]}|_\theta\leq D_2$. 

Given any $x_0\in[a^{(n+1)}]$ and noting that $\diam(\sigma([a^{(n+1)}]))\leq\theta^n$, we can then see that the value of $f(x_0)$ is close to the average value $f\circ\sigma^{-1}_{[a_0]}$ over the $n$-cylinder $\sigma([a^{(n+1)}])$:
\begin{align}
\label{eqn: Pointwise Close to Average}
    \nonumber&f(x_0)-\frac{1}{\mu_{\varphi_1}(\sigma([a^{(n+1)}]))}\int_{\sigma([a^{(n+1)}])}f(\sigma^{-1}_{[a_0]}(x))\ d\mu_{\varphi_1}(x)\\
    \nonumber&=\frac{1}{\mu_{\varphi_1}(\sigma([a^{(n+1)}]))}\int_{\sigma([a^{(n+1)}])}\left[f(\sigma^{-1}_{[a_0]}(\sigma(x_0)))-f(\sigma^{-1}_{[a_0]}(x))\right]\ d\mu_{\varphi_1}(x)\\
    &\leq \frac{1}{\mu_{\varphi_1}(\sigma([a^{(n+1)}]))}\int_{\sigma([a^{(n+1)}])}D_2d_\theta(\sigma(x_0),x)\ d\mu_{\varphi_1}(x)\leq D_2\theta^n.
\end{align}
Combining \eqref{eqn: Average Bound over Cylinders} and \eqref{eqn: Pointwise Close to Average} gives the pointwise estimate for all $x_0\in[a^{(n+1)}]$:
\begin{align}
    \label{eqn: Pointwise Bound on Auxilliary Function}
    \nonumber f(x_0)=f(x_0)&-\frac{1}{\mu_{\varphi_1}(\sigma([a^{(n+1)}]))}\int_{\sigma([a^{(n+1)}])}f(\sigma^{-1}_{[a_0]}(x))\ d\mu_{\varphi_1}(x)\\
    \nonumber&+\frac{1}{\mu_{\varphi_1}(\sigma([a^{(n+1)}]))}\int_{\sigma([a^{(n+1)}])}f(\sigma^{-1}_{[a_0]}(x))\ d\mu_{\varphi_1}(x)\\
    &\leq D_2\theta^n+\frac{\mu_{\varphi_2}(\sigma([a^{(n+1)}]))}{\mu_{\varphi_1}(\sigma([a^{(n+1)}]))}+D_1\left(\frac{\theta^{-n}}{\mu_{\varphi_1}(\sigma([a^{(n+1)}]))}\right)\varepsilon.
\end{align}
By convexity of the exponential function, we have the simple bound $x\leq e^x-1$, which, together with \eqref{eqn: Pointwise Bound on Auxilliary Function} gives us
\begin{align}
\label{eqn: Pointwise Bound on Main Function}
   \nonumber \Bar{\varphi}_1(x_0)-\Bar{\varphi}_2(x_0)\leq f(x_0)-1
    \leq D_2\theta^n&+\left(\frac{\mu_{\varphi_2}(\sigma([a^{(n+1)}]))}{\mu_{\varphi_1}(\sigma([a^{(n+1)}]))}-1\right)\\
    &+D_1\left(\frac{\theta^{-n}}{\mu_{\varphi_1}(\sigma([a^{(n+1)}]))}\right)\varepsilon.
\end{align}
Note that the second and third terms on the right side of \eqref{eqn: Pointwise Bound on Main Function} are of the same form. Indeed
\begin{align*}
    \frac{\mu_{\varphi_2}(\sigma([a^{(n+1)}]))}{\mu_{\varphi_1}(\sigma([a^{(n+1)}]))}-1&=\frac{1}{\mu_{\varphi_1}(\sigma([a^{(n+1)}]))}\left(\mu_{\varphi_2}(\sigma([a^{(n+1)}]))-\mu_{\varphi_1}(\sigma([a^{(n+1)}]))\right)\\
    &=\frac{1}{\mu_{\varphi_1}(\sigma([a^{(n+1)}]))}\left(\int\chi_{\sigma([a^{(n+1)}])}\ d\mu_{\varphi_2}-\int\chi_{\sigma([a^{(n+1)}])}\ d\mu_{\varphi_1}\right)\\
    &\leq
    \frac{1}{\mu_{\varphi_1}(\sigma([a^{(n+1)}]))}|\chi_{\sigma([a^{(n+1)}])}|_\theta\cdot\varepsilon\leq \left(\frac{\theta^{-n}}{\mu_{\varphi_1}(\sigma([a^{(n+1)}]))}\right)\varepsilon.
\end{align*}
Of the two types of terms in \eqref{eqn: Pointwise Bound on Main Function}, the first decreases in $n$, whereas the second and third terms increase in $n$, but are multiplied by $\varepsilon$. The goal now is to choose the correct $n$ that balances both terms so that the result is some positive power of $\varepsilon$.

First, recall the Gibbs property \eqref{eqn: SFT Gibbs}, which says that there exists a constant $K\geq1$ such that for any $n$-cylinder $[b]$ and any $x\in[b]$, we have
\begin{equation*}
\label{eqn: Gibbs Property}
    K^{-1}e^{S_n\Bar{\varphi}_1(x)}\leq\mu_{\varphi_1}([b])\leq Ke^{S_n\Bar{\varphi}_1(x)}.
\end{equation*}
We in fact have that the constant $K$ depends only on $D_0$ and $\theta$, and is hence uniform. Thus
\begin{equation*}
    \frac{\theta^{-n}}{\mu_{\varphi_1}(\sigma([a^{(n+1)}]))}\leq Ke^{D_0n}\cdot\theta^{-n}=Ke^{n(D_0+\log(\theta^{-1}))}.
\end{equation*}
Fix $0<\gamma<1$ (which we will later optimize). We choose $n=n(\varepsilon,\gamma)$ so that
\begin{equation}
\label{eqn: Asymptotics of Second Term}
    e^{n(D_0+\log(\theta^{-1}))}\varepsilon\approx\varepsilon^\gamma,
\end{equation}
which amounts to taking
\begin{equation}
    \label{eqn: Choice of n}
    n=\left\lfloor\frac{\gamma-1}{D_0+\log(\theta^{-1})}\cdot\log\varepsilon\right\rfloor=\lfloor\sigma\log\varepsilon\rfloor,
\end{equation}
where $\sigma:=\frac{\gamma-1}{D_0+\log(\theta^{-1})}<0$. Note that for $\varepsilon>0$ sufficiently small, this ensures $n\ge1$.

For this choice of $n$, we have for the first term
\begin{equation}
\label{eqn: Asymptotics of First Term}
    \theta^n\leq\theta^{-1}e^{\sigma(\log\theta)\log\varepsilon}=\theta^{-1}\varepsilon^{\sigma\log\theta},
\end{equation}
and since $\log\theta<0$, the exponent $\sigma\log\theta>0$. The asymptotics on the right side of \eqref{eqn: Pointwise Bound on Main Function} then come out to $O(\varepsilon^{\min\{\sigma \log\theta,\gamma\}})$, and we recall that
\begin{equation*}
    \sigma\log\theta=\frac{\log(\theta^{-1})}{D_0+\log(\theta^{-1})}(1-\gamma)=\sigma'(1-\gamma),
\end{equation*}
where $\sigma'=\frac{\log(\theta^{-1})}{D_0+\log(\theta^{-1})}$.
To optimize these asymptotics, we choose $\gamma$ such that
\begin{equation}
    \label{eqn: Choice of Exponent}
    \gamma=\sigma'(1-\gamma)\Rightarrow \gamma=\frac{\sigma'}{1+\sigma'}.
\end{equation}

Therefore for every $x_0\in[a^{(n+1)}]$ we have
\begin{equation}
    \Bar{\varphi}_1(x_0)-\Bar{\varphi}_2(x_0)\leq C\varepsilon^\gamma,
\end{equation}
where the constant $C>0$ is uniform, and in particular, doesn't depend on the choice of the $(n+1)$-cylinder. Since the $(n+1)$-cylinders cover $\Sigma_A^+$, we have
\begin{equation*}
    \Bar{\varphi}_1(x)-\Bar{\varphi}_2(x)\leq C\varepsilon^\gamma
\end{equation*}
for every $x\in\Sigma_A^+$. Interchanging the roles of $\Bar{\varphi}_1$ and $\Bar{\varphi}_2$ yields the $C^0$ bound
\begin{equation}
\label{eqn: SFT C0 Bound}
   \| \Bar{\varphi}_1-\Bar{\varphi}_2\|_{C^0}\leq C\varepsilon^\gamma.
\end{equation}
Interpolating between the $C^0$ bound \eqref{eqn: SFT C0 Bound} and the Lipschitz bound $ \| \Bar{\varphi}_1-\Bar{\varphi}_2\|_\theta\leq 2D_0$ coming from Lemma \ref{lem: Lipschitz Bound on Normalized Potential}, we have the desired $\alpha$-H\"older bound (up to decreasing $\gamma$):
\begin{equation*}
     \| \Bar{\varphi}_1-\Bar{\varphi}_2\|_{\theta^\alpha}\leq C\varepsilon^\gamma.
\end{equation*}
\end{proof}

We can now deduce Corollary \ref{cor: Two Sided Wasserstein} using Lemma \ref{lem: Two Sided Reduction}.
\begin{proof}[Proof of Corollary \ref{cor: Two Sided Wasserstein}]
    Using Lemma \ref{lem: Two Sided Reduction}, there exist $\varphi_i^+\in\mathcal{F}_{\sqrt{\theta}}$ and $v_i\in\mathcal{F}_{\sqrt{\theta}}$ such that $\varphi_i=\varphi_i^++v_i-v_i\circ\sigma$, and $\varphi_i^+$ does not depend on past coordinates. We can therefore regard $\varphi_i^+$ as a function on $\Sigma_A^+$. It follows that
    \begin{equation*}
         \|\varphi_1-\varphi_2 \|_{\mathcal{F}_{\sqrt{\theta}}/{\sim}}=\|\varphi^+_1-\varphi^+_2 \|_{\mathcal{F}_{\sqrt{\theta}}/{\sim}}.
    \end{equation*}

    Fix $0<\alpha<1$ and let $\eta:=\theta^{\alpha/2}$.
    We next claim that
    \begin{equation}
    \label{eqn: Cohomology Bound From One Sided Reduction}
         \|\varphi^+_1-\varphi^+_2 \|_{\mathcal{F}_\eta/{\sim}}\leq\|\varphi^+_1-\varphi^+_2 \|_{\mathcal{F}^+_{\eta}/{\sim}}.
    \end{equation}
    To see this, consider the map $\pi\colon\Sigma_A\to\Sigma_A^+$ which forgets the negative coordinates and satisfies $d_\eta^+(\pi(x),\pi(y))\leq d_\eta(x,y)$. Then for every $u\in\mathcal{F}^+_{\eta}$, we have a corresponding $u\circ\pi\in\mathcal{F}_{\eta}$ such that
    \begin{equation*}
       \sup_{x\in\Sigma_A} |\varphi^+_1(x)-\varphi^+_2(x)-u(\pi(\sigma(x)))+u(\pi(x))|=\sup_{x\in\Sigma_A^+} |\varphi^+_1(x)-\varphi^+_2(x)-u(\sigma(x))+u(x)|,
    \end{equation*}
    and hence \eqref{eqn: Cohomology Bound From One Sided Reduction} follows since the left side is the infimum over a larger set and $\pi$ is $1$-Lipschitz. 
    Note by the remark after Lemma \ref{lem: Two Sided Reduction}, we have $\|\varphi_i^+\|_{\sqrt{\theta}}\leq L'$ for some $L'>0$ depending only on $L$ and $\theta$.
    
    The equilibrium state of $\varphi_i^+$ is $\mu_{\varphi_i}$
    (regarded as a measure on $\Sigma_A^+$ by pushing forward by $\pi$),
    and to avoid confusion, we let
    \begin{equation*}
        W_{\sqrt{\theta}}^+(\mu_{\varphi_1},\mu_{\varphi_2})=\sup_{k\in\mathcal{F}_{\sqrt{\theta}}^+,\ |k|_{\sqrt{\theta}}\leq1}\left|\int k\ d \mu_{\varphi_1}-\int k\ d\mu_{\varphi_2} \right|.
    \end{equation*}
    We claim that there exists $C'>0$ such that
    \begin{equation}
        \label{eqn: Bounding Wasserstein by Wasserstein}
        W_{\sqrt{\theta}}^+(\mu_{\varphi_1},\mu_{\varphi_2})\leq C'W_{\theta}(\mu_{\varphi_1},\mu_{\varphi_2})^{1/2}.
    \end{equation}
     From \eqref{eqn: Cohomology Bound From One Sided Reduction},  \eqref{eqn: Bounding Wasserstein by Wasserstein} and Theorem \ref{thm: Main Theorem}, we have
     \begin{equation*}
         \|\varphi_1-\varphi_2 \|_{\mathcal{F}_{\eta}/{\sim}}\leq\|\varphi^+_1-\varphi^+_2 \|_{\mathcal{F}^+_{\eta}/{\sim}}\leq C W_{\sqrt{\theta}}^+(\mu_{\varphi_1},\mu_{\varphi_2})^\gamma\leq C(C')^\gamma W_{\theta}(\mu_{\varphi_1},\mu_{\varphi_2})^{\gamma/2},
     \end{equation*}
     for some $C>0$, $0<\gamma<1$.
     
     It remains to prove \eqref{eqn: Bounding Wasserstein by Wasserstein}.
     For $k\in\mathcal{F}_{\sqrt{\theta}}^+$ such that $|k|_{\sqrt{\theta}}\leq1$, define $K=k\circ\pi\colon\Sigma_A\to\mathbb{R}$. Then
     \begin{equation*}
         \int k\ d\mu_{\varphi_i}=\int K\ d\mu_{\varphi_i}.
     \end{equation*}
     (Here we use an abuse of notation, where the equilibrium state restricted to $\Sigma_A^+$ is defined to be the pushforward under $\pi$.) We compute for $x,y\in\Sigma_A$
     \begin{align*}
         |K(x)-K(y)|&=|k(\pi(x))-k(\pi(y))|\leq d_{\sqrt{\theta}}(\pi(x),\pi(y))\\
         &=\theta^{N^+(\pi(x),\pi(y))/2}\leq\theta^{N(x,y)/2}=d_\theta(x,y)^{1/2}.
     \end{align*}
     Thus $K$ is $1/2$-H\"older with respect to the $d_\theta$ metric on $\Sigma_A$. We approximate $K$ with a $d_\theta$-Lipschitz function $K_n
     \in\mathcal{F}_\theta$ with the following properties:
     \begin{enumerate}
         \item $|K-K_n|_0\leq \theta^{n/2}$;
         \item $|K_n|_\theta\leq 3\theta^{-n/2}$.
     \end{enumerate}
     We construct $K_n$ to be constant on centered $n$-cylinders, with values given by arbitrary values of $K$. To be precise, for each centered $n$-cylinder $[a^{(n)}]$, take an arbitrary representative $x_{[a^{(n)}]}\in[a^{(n)}]$ and define $K_n$ by
     \begin{equation*}
         K_n(x)=K(x_{[a^{(n)}]})\ \text{for every}\ x\in[a^{(n)}].
     \end{equation*}
     Then for any $x\in\Sigma_A$, there exists some $n$-cylinder $[a^{(n)}]$ containing $x$ and we have 
     \begin{equation*}
         |K(x)-K_n(x)|=|K(x)-K(x_{[a^{(n)}]})|\leq d_{\sqrt{\theta}}(x,x_{[a^{(n)}]})\leq\theta^{n/2}.
     \end{equation*}
     If $x,y\in [a^{(n)}]$ then by construction $K_n(x)-K_n(y)=0.$ So assume $x$ and $y$ are in different $n$-cylinders $[a^{(n)}]$ and $[b^{(n)}]$, and hence $x$ and $y$ have their first disagreement at position $m$ for some $|m|\leq n$. We can therefore estimate
     \begin{align*}
         |K_n(x)-K_n(y)|&\leq |K_n(x)-K(x)|+|K(x)-K(y)|+|K_n(y)-K(y)|\\
         &\leq 2\theta^{n/2}+d_\theta(x,y)^{1/2}=2\theta^{n/2}+\theta^{|m|/2}.
     \end{align*}
    Dividing both sides by $d_\theta(x,y)=\theta^{|m|}$ gives
    \begin{align*}
        \frac{|K_n(x)-K_n(y)|}{d_\theta(x,y)}\leq2\theta^{\frac{n}{2}-|m|}+\theta^{-|m|/2}\leq 2\theta^{\frac{n}{2}-n}+\theta^{-n/2}=3\theta^{-n/2},
    \end{align*}
    where we used $\theta^{-|m|}\leq\theta^{-n}$.

    We next use $K_n$ to obtain the desired bound \eqref{eqn: Bounding Wasserstein by Wasserstein}. We have
    \begin{align*}
        \left|\int k\ d\mu_{\varphi_1}-\int k\ d\mu_{\varphi_2} \right|&= \left|\int K\ d\mu_{\varphi_1}-\int K\ d\mu_{\varphi_2} \right|\\
        &\leq  \left|\int K-K_n\ d\mu_{\varphi_1}\right|+\left|\int K-K_n\ d\mu_{\varphi_2}\right|+\left|\int K_n\ d\mu_{\varphi_1}-\int K_n\ d\mu_{\varphi_2} \right| \\
        &\leq 2\theta^{n/2}+3C\theta^{-n/2}W_{\theta}(\mu_{\varphi_1},\mu_{\varphi_2}).
    \end{align*}
    Selecting $n$ so that $\theta^{n/2}\approx W_{\theta}(\mu_{\varphi_1},\mu_{\varphi_2})^{1/2}$ gives us
    \begin{equation}
    \label{eqn: Penultimate Wasserstein Bound}
        \left|\int k\ d\mu_{\varphi_1}-\int k\ d\mu_{\varphi_2} \right|\leq C'W_{\theta}(\mu_{\varphi_1},\mu_{\varphi_2})^{1/2}
    \end{equation} 
    for some uniform $C'>0$. Now taking the supremum over $k\in\mathcal{F}_{\sqrt{\theta}}^+$ with $|k|_{\sqrt{\theta}}\leq1$ in \eqref{eqn: Penultimate Wasserstein Bound} gives \eqref{eqn: Bounding Wasserstein by Wasserstein}, finishing the proof.
\end{proof}

\section{Proof of Theorem \ref{thm: Anosov Wasserstein}}
\label{sec: Proof of Anosov Wasserstein}
Throughout this section we assume that our Riemannian metric is adapted to the Anosov diffeomorphism. 

Recall from Section \ref{sec: Conditional Measures} that for $r>0$ sufficiently small, letting $U_r(x)$ be as in \eqref{eqn: Unstable Disc}, we have a unique measure class $[\mu_{\varphi,x}^u]$ of conditional measures on $U_r(x)$. 
To simplify the notation in later expressions, we will adopt the notation $U_r^n(x):=f^{-n}(U_r(f^n(x)))$.
For every $x\in M$, we want to pick a distinguished representative of the measure class $[\mu_{\varphi,x}^u]$ as follows:
Fix $0<r_0<r_1<r$, which will be specified later, and fix a smooth nonnegative cutoff function 
\begin{equation}
    \label{eqn: Cutoff Function}
    \chi\colon[0,\infty)\to[0,1]\ \text{such that}\ \chi(t)=
    \begin{cases}
    1 & \text{if } t < r_0 \\
    0   & \text{if } t \ge r_1
\end{cases}.
\end{equation}
On $U_r(x)$, set $\chi_x\colon U_r(x)\to [0,1]$, $\chi_x(z)=\chi(d^u_x(x,z)),$ where $d^u_x$ is the induced metric on the leaf $W^u(x)$. The parameters $r_0<r_1$ will be chosen so that $f^{-1}(\supp(\chi_{f(x)}))\subset\{\chi_x\equiv1\}$. In other words, $U^1_{r_1}(x)\subset U_{r_0}(x)$. Since the metric is adapted and $f^{-1}$ is uniformly contracting on unstable manifolds, this is possible.

Since $\mu_{\varphi,x}^u$ is fully supported in $U_r(x)$ (see for instance \cite{Bowen74Book}), we have
\begin{equation*}
    \int_{U_r(x)}\chi_x(z)\ d\mu_{\varphi,x}^u(z)>0.
\end{equation*}
We then define our \emph{distinguished conditional measure on $U_r(x)$} (or $\chi$-distinguished if we want to emphasize the choice of the cutoff function) by
\begin{equation}
    \label{eqn: Distinguished Conditional Measure}
    \mu_{\varphi,x}^{u,\chi}=\frac{\mu_{\varphi,x}^u}{\int_{U_r(x)}\chi_x(z)\ d\mu_{\varphi,x}^u(z)}.
\end{equation}
Note that this is independent of the choice of representative $\mu_{\varphi,x}^u$ of $[\mu_{\varphi,x}^u]$, and by construction $\int \chi_x\ d\mu_{\varphi,x}^{u,\chi}=1$ for every $x\in M$.
The role of normalizing by this smooth cutoff $\chi$ is to make the Jacobian in the following proposition H\"older continuous. Note that $U^1_r(x)\subset U_r(x)$.
\begin{prop}
\label{prop: Distinguished Jacobian}
    There exists a globally defined H\"older continuous function defined by
    \begin{equation}
    \label{eqn: Integral Def of Distinguished Jacobian}
        J_\chi\varphi(x)=\int_{U_r(x)}\chi_{f(x)}(f(z))\ d\mu_{\varphi,x}^{u,\chi}(z),
    \end{equation}
    and a constant $C\geq1$ such that $C^{-1}\leq J_\chi\varphi(x)\leq C$. Moreover, $J_\chi\varphi$ satisfies
    \begin{equation}
        \label{eqn: Distinguished Jacobian}
        J_\chi\varphi(x)=\frac{d(f_*(\mu_{\varphi,x}^{u,\chi}|_{U^1_r(x)}))}{d\mu_{\varphi,f(x)}^{u,\chi}},
    \end{equation}
    for every $x\in M$.
\end{prop}

\begin{proof}
    We first prove \eqref{eqn: Distinguished Jacobian}.
    Since the measure class $[\mu_{\varphi,x}^{u}]$ is preserved by $f_*$, we have $[f_*(\mu_{\varphi,x}^{u,\chi}|_{U^1_r(x)})]=[\mu_{\varphi,f(x)}^{u,\chi}]$. Therefore there exists a constant $c(x)>0$ such that 
    \begin{equation*}
        f_*(\mu_{\varphi,x}^{u,\chi}|_{U^1_r(x)})=c(x)\mu_{\varphi,f(x)}^{u,\chi}.
    \end{equation*}
    To see that $c(x)=J_\chi\varphi(x)$, we integrate both sides against $\chi_{f(x)}$:
    \begin{align*}
        &\int\chi_{f(x)}(z)\ d(c(x)\mu_{\varphi,f(x)}^{u,\chi})=c(x)\int_{U_r(f(x))}\chi_{f(x)}(z)\ d\mu_{\varphi,f(x)}^{u,\chi}=c(x)\\
        &\int\chi_{f(x)}(z)\ d(f_*(\mu_{\varphi,x}^{u,\chi}|_{U^1_r(x)}))=
        \int_{U^1_r(x)}\chi_{f(x)}(f(z))\ d\mu_{\varphi,x}^{u,\chi}=\int_{U_r(x)}\chi_{f(x)}(f(z))\ d\mu_{\varphi,x}^{u,\chi},
    \end{align*}
    where the last equality follows since $\supp(\chi_{f(x)}\circ f)\subset U^1_r(x)$.
   
    Since the functions $\chi_{f(x)}$ and measures $\mu_{\varphi,x}^{u,\chi}$ are well defined for every $x\in M$, $J_\chi\varphi(x)$ is a pointwise well-defined positive function. It remains to verify H\"older continuity.
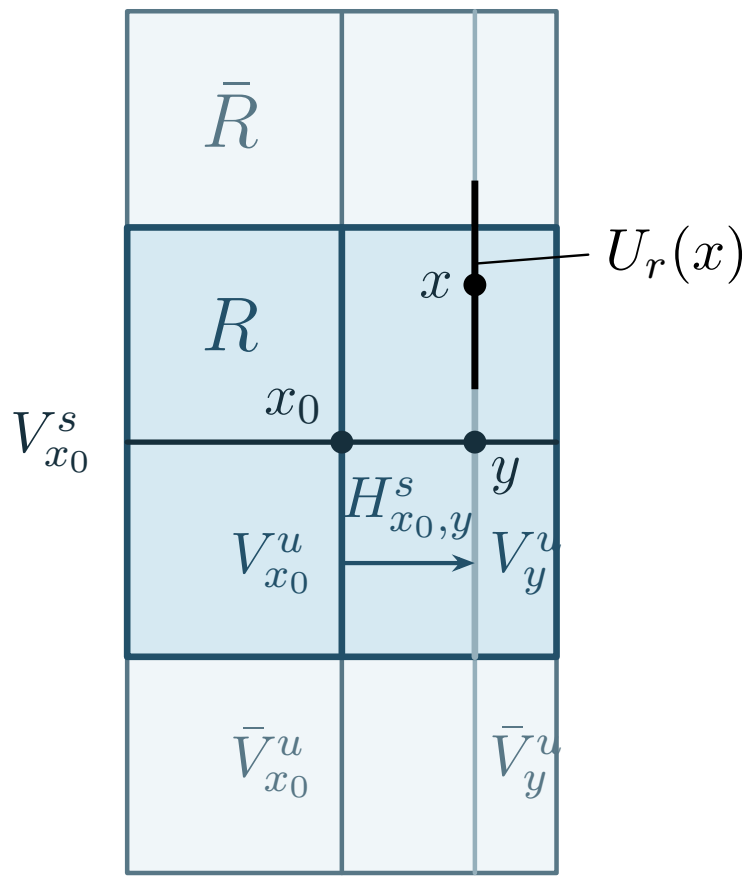
\begin{figure}
    \centering
    \label{fig: Nested Rectangles}
\begin{tikzpicture}[x=1cm,y=1cm,font=\small,inner sep=2pt,
                     line cap=round,line join=round]
  \definecolor{outerfill}{HTML}{F0F6F9}
  \definecolor{innerfill}{HTML}{D6E9F2}
  \definecolor{outeredge}{HTML}{587786}
  \definecolor{inneredge}{HTML}{225069}
  \definecolor{ink}{HTML}{162F3C}
  \definecolor{yplaque}{HTML}{95AFBB}
  \tikzset{
    outer/.style={draw=outeredge,line width=0.85pt},
    inner/.style={draw=inneredge,line width=1.25pt},
    point/.style={circle,fill=ink,inner sep=0pt,minimum size=4.3pt}
  }

  \def\innerheight{1.42}
  \def\stablewidth{\innerheight} 
  \def\outerheight{2.85}
  \def\yposition{0.88}
  \def\xheight{1.04}
  \def\ballradius{0.69}
  \coordinate (basepoint) at (0,0);
  \coordinate (y) at (\yposition,0);
  \coordinate (x) at (\yposition,\xheight);

  \foreach \h/\shadecolor in {\outerheight/outerfill,\innerheight/innerfill}
    \fill[\shadecolor] (-\stablewidth,-\h) rectangle (\stablewidth,\h);
  \foreach \h/\edge in {\outerheight/outer,\innerheight/inner}{
    \draw[\edge] (-\stablewidth,-\h) rectangle (\stablewidth,\h);
    \draw[\edge] (0,-\h) -- (0,\h);
    \draw[\edge,draw=yplaque] (\yposition,-\h) -- (\yposition,\h);
  }
  \node[text=outeredge,font=\large] at (-0.74,2.16) {$\bar R$};
  \node[text=inneredge,font=\large] at (-0.74,0.78) {$R$};

  \draw[ink,line width=1pt] (-\stablewidth,0) -- (\stablewidth,0);
  \node[left=4pt,text=ink] at (-\stablewidth,0) {$V^s_{x_0}$};
  \node[point] at (basepoint) {};
  \node[above left=2pt,text=ink] at (basepoint) {$x_0$};
  \node[point] at (y) {};
  \node[below right=1pt,text=ink] at (y) {$y$};
  \draw[inneredge,line width=0.8pt,-{Stealth[length=4.3pt]}]
    (0,-0.80) -- node[midway,above=2pt,text=inneredge] {$H^s_{x_0,y}$}
    (\yposition,-0.80);

  \node[left=3pt,text=inneredge] at (0,-0.80) {$V^u_{x_0}$};
  \node[left=3pt,text=outeredge] at (0,-2.12) {$\bar V^u_{x_0}$};
  \node[right=0.5pt,text=inneredge] at (\yposition,-0.80) {$V^u_y$};
  \node[right=0.5pt,text=outeredge] at (\yposition,-2.12) {$\bar V^u_y$};

  \draw[black,line width=1.3pt,line cap=butt]
    ([yshift=-\ballradius cm]x) -- ([yshift=\ballradius cm]x);
  \node[point,fill=black] at (x) {};
  \node[left=2pt,text=ink] at (x) {$x$};
  \draw[black,line width=0.45pt] ([yshift=4pt]x) -- (1.63,1.24)
    node[right=1pt] {$U_r(x)$};
\end{tikzpicture}
\caption{Configuration of the inner and outer rectangles.}
\end{figure}
    We will prove H\"older continuity locally on well chosen rectangles. Fix $x_0\in M$ and let $V^s_{x_0}$ be a sufficiently small stable manifold segment centered at $x_0$. Fix $\varepsilon,\rho>0$ sufficiently small such that $r+\varepsilon<\rho$, and let $V_{x_0}^u=W_\varepsilon^u(x_0)$ and $\Bar{V}_{x_0}^u=W^u_\rho(x_0)$. We form two rectangles centered at $x_0$ with the same stable base: $R:=[V_{x_0}^u,V_{x_0}^s]\subset[\Bar{V}^u_{x_0},V^s_{x_0}]=:\Bar{R}$ (see Figure \ref{fig: Nested Rectangles}). We will prove continuity of $J_\chi\varphi$ for all $x\in R$. For $y\in V^s_{x_0}$, let $V^u_y=H_{x_0,y}^s(V^u_{x_0})$, and $\Bar{V}^u_y=H_{x_0,y}^s(\Bar{V}^u_{x_0})$. As long as $V^s_{x_0}$ is sufficiently small, then for every $y\in V^s_{x_0}$ and $x\in V^u_y$, we have $U_r(x)\subset\Bar{V}^u_y$. Now consider the Rokhlin disintegration of $\mu_\varphi$ on $\Bar{R}$ with conditional measures $\{\lambda_x^u\}_{x\in V^s_{x_0}}$ along every unstable plaque of $\Bar{R}$.

    For $x\in R$, we write
    \begin{align*}
        J_\chi\varphi(x)&=\int_{U_r(x)}\chi_{f(x)}(f(z))\ d\mu_{\varphi,x}^{u,\chi}(z)=\frac{\int_{U_r(x)}\chi_{f(x)}(f(z))\ d\lambda_y^u(z)}{\int\chi_x(z)\ d\lambda_y^u(z)}\\
        &=\frac{\int_{\Bar{V}^u_y}\chi_{f(x)}(f(z))\ d\lambda_y^u(z)}{\int_{\Bar{V}^u_y}\chi_x(z)\ d\lambda_y^u(z)}=:\frac{N_\chi(x)}{D_\chi(x)},
    \end{align*}
    where $y=[x_0,x]\in V^s_{x_0}$. The benefit of writing $J_\chi\varphi(x)$ this way is that for $x,x'\in V^u_y$, the integrals defining $N_\chi(x)$ and $N_\chi(x')$ will be over the same leaf $\Bar{V}^u_y$, and likewise for $D_\chi$. Fixing $y\in V^s_{x_0}$ and $x,x'\in V^u_y$, we have
    \begin{align*}
        N_\chi(x)-N_\chi(x')&=\int_{\Bar{V}^u_y}\left[\chi_{f(x)}(f(z))-\chi_{f(x')}(f(z))\right]\ d\lambda^u_y(z)\\
        &=\int_{\Bar{V}^u_y}\left[\chi(d^u_{f(y)}(f(x),f(z)))-\chi(d^u_{f(y)}(f(x'),f(z)))\right]\ d\lambda^u_y(z).
    \end{align*}
    Using the reverse triangle inequality, we have

    \begin{align*}
        |N_\chi(x)-N_\chi(x')|&\leq\int_{\Bar{V}^u_y}|\chi|_{Lip}\left|d^u_{f(y)}(f(x),f(z))-d^u_{f(y)}(f(x'),f(z))\right|\ d\lambda^u_y\\
        &\leq |\chi|_{Lip}\lambda^u_y(\Bar{V}^u_y)d^u_{f(y)}(f(x),f(x'))
        \leq |f|_{Lip}|\chi|_{Lip}\lambda^u_y(\Bar{V}^u_y)d^u_{y}(x,x').
    \end{align*}
    Thus $N_\chi$ is Lipschitz continuous along every unstable plaque of $R$.

    Next we will show that $N_\chi$ is H\"older along the stable plaques of $R$. Take $y\in R$ and $y'\in V^s_{y}$. Let $x=[x_0,y]$, $x'=[x_0,y']$. Then
    \begin{equation*}
        N_\chi(y)-N_\chi(y')=\int_{\Bar{V}^u_x}\chi_{f(y)}(f(z))\ d\lambda^u_x(z)-\int_{\Bar{V}^u_{x'}}\chi_{f(y')}(f(w))\ d\lambda^u_{x'}(w).
    \end{equation*}
    By Lemma \ref{lem: Abs Continuity of Conditionals}, we have
    \begin{equation*}
        \lambda^u_{x'}=(H_{x,x'}^s)_*\left(\frac{e^{\Omega^s_{x,x'}(\cdot)}}{Z_x(x')}\lambda^u_x\right),\ \text{where}\ Z_x(x')=\int_{\Bar{V}^u_x}e^{\Omega^s_{x,x'}(z)}\ d\lambda^u_x(z).
    \end{equation*}
    We therefore write
    \begin{align}
         N_\chi(y)-N_\chi(y')\nonumber&=\int_{\Bar{V}^u_x}\left[\chi_{f(y)}(f(z))-\chi_{f(y')}(f(H_{x,x'}^s(z)))\frac{e^{\Omega^s_{x,x'}(z)}}{Z_x(x')}\right] \ d\lambda^u_x(z)\\
         \label{eqn: Stable Holder Term1}&=\int_{\Bar{V}^u_x}\chi_{f(y)}(f(z))\left[1-\frac{e^{\Omega^s_{x,x'}(z)}}{Z_x(x')}\right]\ d\lambda^u_x(z)\\
         \label{eqn: Stable Holder Term2}&+\int_{\Bar{V}^u_x}\left[\chi_{f(y)}(f(z))-\chi_{f(y')}(f(H_{x,x'}^s(z)))\right]\frac{e^{\Omega^s_{x,x'}(z)}}{Z_x(x')}\ d\lambda^u_x(z).
    \end{align}

Since $x'\mapsto\frac{e^{\Omega^s_{x,x'}(\cdot)}}{Z_x(x')}$ is uniformly $\beta_0$-H\"older 
and $\frac{e^{\Omega^s_{x,x}(\cdot)}}{Z_x(x)}\equiv1$, the term \eqref{eqn: Stable Holder Term1} is bounded by $Cd(x,x')^{\beta_0}$. By $\kappa$-H\"older continuity of the unstable holonomy (Proposition \ref{prop: Holder continuity of Holonomy}), we have
$Cd(x,x')^{\beta_0}\leq C'd(y,y')^{\kappa\beta_0}$.
Next, note that $\chi_{f(y')}(f(H_{x,x'}^s(z)))=\chi_{f(y')}(H_{f(x),f(x')}^s(f(z)))=\chi(d^u_{f(y')}(f(y'),H_{f(x),f(x')}^s(f(z))))=\chi(d^u_{f(y')}(H_{f(x),f(x')}^s(f(y)),H_{f(x),f(x')}^s(f(z))))$. Thus
\begin{align*}
\label{eqn: Comparison of different unstable distances}
  \nonumber  &|\chi_{f(y)}(f(z))-\chi_{f(y')}(f(H_{x,x'}^s(z)))|\\
    &\leq |\chi|_{Lip}\left|d^u_{f(y)}(f(y),f(z))-d^u_{f(y')}(H_{f(x),f(x')}^s(f(y)),H_{f(x),f(x')}^s(f(z))) \right|,
\end{align*}
and once again by $\kappa$-H\"older continuity of the stable and unstable foliations there exists some $C>0$ such that \eqref{eqn: Change in leaf distance under holonomy} holds, and hence \eqref{eqn: Stable Holder Term2} is bounded by $Cd(y,y')^\kappa$, since $\frac{e^{\Omega^s_{x,x'}(z)}}{Z_x(x')}$ is uniformly bounded.

Therefore $N_\chi$ varies $\kappa\beta_0-$H\"older continuously on each $V^s_{x}$. Since $N_\chi$ is uniformly Lipschitz along every unstable plaque of $R$, we conclude that $N_\chi$ is H\"older continuous on $R$. An identical argument yields that $D_\chi$ is H\"older continuous on $R$. It remains to prove the stated bounds. Notice first that since $\lambda_x^u$ is a probability measure for every $x\in R$, and $|\chi|\leq1$, we have $N_\chi(x),D_\chi(x)\leq 1$ for every $x\in R$. It remains to establish uniform lower bounds, and for concreteness we will establish a lower bound for $D_\chi(x)$. We have
\begin{equation*}
    D_\chi(x)=\int_{\bar V^u_x}\chi_x(z)\ d\lambda_x^u(z)\geq\lambda_x^u(U_{r_0}(x))=\lambda_x^u(B^u_1(x,r_0)),
\end{equation*}
where we note that the $n=1$ unstable Bowen ball $B_1^u(x,r_0)=U_{r_0}(x)$. Then by \eqref{eqn: Unstable Gibbs Property} we have
\begin{equation*}
    \lambda_x^u(B^u_1(x,r_0))\geq C_{L,r_0}^{-1}e^{\varphi(x)-P(\varphi)}\geq C_{L,r_0}^{-1}e^{-2L-h_{top}}.
\end{equation*}
Therefore we have some $0<c<1$ uniform in $x\in M$ and $\|\varphi\|_{C^\alpha}\leq L$ such that
\begin{equation}
    \label{eqn: Bounds on Normalization}
    c\leq N_\chi(x), D_\chi(x)\leq1.
\end{equation}
This gives the desired bound on $J_\chi\varphi(x)$.
\end{proof}
We set $\beta_1:=\kappa\beta_0$, so that $J_\chi\varphi$ is $\beta_1$-H\"older continuous.
We will next show that $J_\chi\varphi$ gives rise to a representative of the $C^{\beta_1}$-cohomology class of $\varphi$:
\begin{prop}
\label{prop: Distinguished Cohomology Rep}
    Let $\hat{\varphi}_\chi(x):=\log J_\chi\varphi(x)$. Then there exists a $\beta_1$-H\"older continuous $u_\chi: M\to\mathbb{R}$ such that $\hat{\varphi}_\chi=\varphi-P(\varphi)+u_\chi\circ f-u_\chi$.
\end{prop}

We will prove Proposition \ref{prop: Distinguished Cohomology Rep} using the Liv\v sic theorem together with the unstable Gibbs property \eqref{eqn: Unstable Gibbs Property}. For convenience, we state a version of Proposition \ref{prop: Unstable Gibbs} for the distinguished conditional measures $\mu_{\varphi,x}^{u,\chi}$:
\begin{lemma}
    \label{lem: Unstable Gibbs Normalized}
    For every sufficiently small $\varepsilon>0$, there exists $C_\varepsilon\ge1$ such that
    \begin{equation}
        \label{eqn: Unstable Gibbs Property Normalized}
        C_\varepsilon^{-1}e^{S_n\varphi(x)-nP(\varphi)}\leq\mu_{\varphi,x}^{u,\chi}(B^u_n(x,\varepsilon))\le C_\varepsilon e^{S_n\varphi(x)-nP(\varphi)},
    \end{equation}
    for every $x\in M$ and every $n\ge1$.
\end{lemma}
This follows from Proposition \ref{prop: Unstable Gibbs} and our bounds \eqref{eqn: Bounds on Normalization}.

\begin{proof}[Proof of Proposition \ref{prop: Distinguished Cohomology Rep}]
    By \eqref{eqn: Distinguished Jacobian}, $\hat{\varphi}_\chi$ satisfies 
    \begin{equation}
    \label{eqn: Distinguishe Rep in terms of RN}
        \frac{d(f_*(\mu_{\varphi,x}^{u,\chi}|_{U^1_r(x)}))}{d\mu_{\varphi,f(x)}^{u,\chi}}=e^{\hat{\varphi}_\chi(x)}.
    \end{equation}
    We will show by induction that 
    \begin{equation}
    \label{eqn: Inductive formula for Distinguished Rep}
        \frac{d(f^n_*(\mu_{\varphi,x}^{u,\chi}|_{U^n_r(x)}))}{d\mu_{\varphi,f^n(x)}^{u,\chi}}=e^{S_n\hat{\varphi}_\chi(x)}.
    \end{equation}
    The base case is \eqref{eqn: Distinguished Jacobian}. Suppose \eqref{eqn: Inductive formula for Distinguished Rep} holds for $n$. First, note that $U^{n+1}_r(x)=f^{-(n+1)}(U_r(f^{n+1}(x)))=f^{-n}\left(f^{-1}(U_r(f^{n+1}(x)))\right)$. Restricting \eqref{eqn: Inductive formula for Distinguished Rep} to $f^{-1}(U_r(f^{n+1}(x)))\subset U_r(f^n(x))$ gives
    \begin{align*}
        \left(f^n_*(\mu_{\varphi,x}^{u,\chi}|_{U^n_r(x)})\right)\bigg|_{f^{-1}(U_r(f^{n+1}(x)))}&=f^n_*(\mu_{\varphi,x}^{u,\chi}|_{U^{n+1}_r(x)})\\
        &=e^{S_n\hat{\varphi}_\chi(x)}\mu_{\varphi,f^n(x)}^{u,\chi}\bigg|_{f^{-1}(U_r(f^{n+1}(x)))}.
    \end{align*}
    We push forward by $f$ once more and use \eqref{eqn: Distinguishe Rep in terms of RN}:
    \begin{align*}
        f^{n+1}_*(\mu_{\varphi,x}^{u,\chi}|_{U^{n+1}_r(x)})&=e^{S_n\hat{\varphi}_\chi(x)}f_*\left(\mu_{\varphi,f^n(x)}^{u,\chi}\big|_{f^{-1}(U_r(f^{n+1}(x)))}\right)\\
        &=e^{S_n\hat{\varphi}_\chi(x)}e^{\hat{\varphi}_\chi(f^n(x))}\mu_{\varphi,f^{n+1}(x)}^{u,\chi}\\
        &=e^{S_{n+1}\hat{\varphi}_\chi(x)}\mu_{\varphi,f^{n+1}(x)}^{u,\chi},
    \end{align*}
    which concludes the induction.

    Now let $x\in M$ be such that $f^n(x)=x$ for some $n\in\mathbb{N}$, and let $0<\varepsilon<r$ be sufficiently small.

    \begin{lemma}
        \label{lem: Pullback of Bowen Balls}
        $f^{-kn}(B^u_1(x,\varepsilon))=B^u_{kn+1}(x,\varepsilon)$, for every $k\in\mathbb{N}$.
    \end{lemma}
    \begin{proof}
        Let $y\in f^{-kn}(B^u_1(x,\varepsilon))$. Then $f^{kn}(y)\in B^u_1(x,\varepsilon)$, or equivalently $d^u_x(f^{kn}(y),x)<\varepsilon$. Since $f^{-1}$ is a one-step contraction along unstable manifolds, this implies that $d^u_{f^i(x)}(f^i(y),f^i(x))<\varepsilon$, $i=0,\cdots,kn$, where here we used $f^{-kn}(x)=x$. Thus $y\in B_{kn+1}^u(x,\varepsilon)$.

        For the other direction, let $y\in B_{kn+1}^u(x,\varepsilon)$. Then by definition 
        \begin{equation*}
            d^u_x(f^{kn}(y),x)=d^u_{f^{kn}(x)}(f^{kn}(y),f^{kn}(x))<\varepsilon,
        \end{equation*}
        so $f^{kn}(y)\in B^u_1(x,\varepsilon)$. Thus $y\in f^{-kn}(B^u_1(x,\varepsilon))$.
    \end{proof}
    We therefore have
    \begin{align}
    \label{eqn: Bowen Ball to Ergodic Sum}
        \mu_{\varphi,x}^{u,\chi}(B^u_{kn+1}(x,\varepsilon))=\mu_{\varphi,x}^{u,\chi}(f^{-kn}B^u_1(x,\varepsilon))
        &=\mu_{\varphi,x}^{u,\chi}\big|_{f^{-kn}(U_r(f^{kn}(x)))}(f^{-kn}B^u_1(x,\varepsilon))\\
        &=e^{S_{kn}\hat{\varphi}_\chi(x)}\mu_{\varphi,x}^{u,\chi}(B^u_1(x,\varepsilon)).
    \end{align}
    Substituting \eqref{eqn: Bowen Ball to Ergodic Sum} into the conditional Gibbs property \eqref{eqn: Unstable Gibbs Property Normalized} at time $kn+1$ gives

    \begin{equation*}
         C_\varepsilon^{-1}e^{S_{kn+1}\varphi(x)-(kn+1)P(\varphi)}\leq e^{S_{kn}\hat{\varphi}_\chi(x)}\mu_{\varphi,x}^{u,\chi}(B^u_1(x,\varepsilon))\le C_\varepsilon e^{S_{kn+1}\varphi(x)-(kn+1)P(\varphi)},
    \end{equation*}
    and noting that since $f^n(x)=x$, we may rewrite $S_{kn+1}\varphi(x)-(kn+1)P(\varphi)=kS_n\varphi(x)-knP(\varphi)+\varphi(x)-P(\varphi)$, we get the bound
    \begin{equation}
    \label{eqn: Gibbs Bound on Ergodic sums1}
         C_\varepsilon^{-1}e^{kS_{n}\varphi(x)-knP(\varphi)}e^{\inf\varphi-P(\varphi)}\leq e^{kS_{n}\hat{\varphi}_\chi(x)}\mu_{\varphi,x}^{u,\chi}(B^u_1(x,\varepsilon))\le C_\varepsilon e^{kS_{n}\varphi(x)-knP(\varphi)}e^{\sup\varphi-P(\varphi)}.
    \end{equation}
    Taking logarithms in \eqref{eqn: Gibbs Bound on Ergodic sums1} and dividing by $k$ yields
    \begin{align}
        \label{eqn: Gibbs Bound on Ergodic sums2}
        \frac{-\log C_\varepsilon}{k}+S_n(\varphi-P(\varphi))+\frac{\inf\varphi-P(\varphi)}{k}&\leq S_n\hat{\varphi}_\chi(x)+\frac{\log(\mu_{\varphi,x}^{u,\chi}(B^u_1(x,\varepsilon)))}{k}\\
        &\leq\frac{\log C_\varepsilon}{k}+S_n(\varphi-P(\varphi))+\frac{\sup\varphi-P(\varphi)}{k}.
    \end{align}
    Letting $k\to\infty$ in \eqref{eqn: Gibbs Bound on Ergodic sums2} gives
    \begin{equation}
        \label{eqn: Periodic Data Match}
        S_n\hat{\varphi}_\chi(x)=S_n(\varphi-P(\varphi)).
    \end{equation}
    Since the periodic point $x$ was arbitrary, the Liv\v sic theorem \cite{Livšic_1972} gives
    $\hat{\varphi}_\chi=\varphi-P(\varphi)+u_\chi\circ f-u_\chi$ for some $u_\chi\in C^{\beta_1}(M)$.
\end{proof}

Let us now assume we have two potentials $\varphi_1,\varphi_2\in C^\alpha(M)$ with $\|\varphi_1\|_{C^\alpha(M)},\|\varphi_2\|_{C^\alpha(M)}\leq L$ and equilibrium states $\mu_{\varphi_1}$ and $\mu_{\varphi_2}$. Using the same cutoff function $\chi$, we have the corresponding cohomologous (up to a constant) potentials $\hat{\varphi}_{1,\chi},\hat{\varphi}_{2,\chi}\in C^{\beta_1}(M)$.
We will prove Theorem \ref{thm: Anosov Wasserstein} by estimating $\|\hat{\varphi}_{1,\chi}-\hat{\varphi}_{2,\chi}\|_{C^0(M)}$.

At a given point $x\in M$, we let $\mu_{\varphi_i,x}^{u,\chi}$ be the distinguished conditional measure of $\mu_{\varphi_i}$ on $U_r(x)$, and let $\nu_{i,x}^u:=\chi_x\cdot\mu_{\varphi_i,x}^{u,\chi}$ so that each $\nu_{i,x}^u$ is a probability measure on $U_r(x)$. Let
\begin{equation}
    \label{eqn: Leafwise Wasserstein}
    W_1^u(\nu_{1,x}^u,\nu_{2,x}^u):=\sup_{k\in\lip(U_r(x)),|k|_{Lip}\leq1}\left|\int_{U_r(x)}k\ d\nu_{1,x}^u-\int_{U_r(x)}k\ d\nu_{2,x}^u\right|,
\end{equation}
    where $\lip(U_r(x))$ is the space of functions on $U_r(x)$ which are Lipschitz with respect to the induced Riemannian metric.
    We will next show how to bound this leafwise Wasserstein distance in terms of $W_1(\mu_{\varphi_1},\mu_{\varphi_2})$.
    \begin{prop}
        \label{prop: Leafwise Wasserstein Bound}
        There exist $C>0$, $0<\gamma\le1$ depending only on $L$ such that 
        \begin{equation}
            \label{eqn: Bounding Leafwise Wasserstein}
            W_1^u(\nu_{1,x}^u,\nu_{2,x}^u)\leq CW_1(\mu_{\varphi_1},\mu_{\varphi_2})^\gamma.
        \end{equation}
    \end{prop}
\begin{proof}
    Fix $k\in\lip(U_r(x))$ with $|k|_{Lip}\le1$. Since both $\nu_{i,x}^u$ are probability measures, we can add a constant to $k$ without changing the difference of integrals defining \eqref{eqn: Leafwise Wasserstein}. For convenience, we normalize so that $k(x)=0$.

    Define $b(z)=k(z)\chi_x(z)$. Then 
    \begin{equation*}
        \int_{U_r(x)}k\ d\nu_{i,x}^u=\int_{U_r(x)}b(z)\ d\mu_{\varphi_i,x}^{u,\chi},
    \end{equation*}
    and $|b|_{Lip}\leq\|k\|_{Lip}\|\chi_x\|_{\lip}$. Since $k$ is $1$-Lipschitz and equal to $0$ at $x$, we have $\|k\|_{C^0(U_r(x))}\leq r$. Since $\chi$ is a fixed Lipschitz function and $d^u_x(x,\cdot)$ is uniformly Lipschitz in $x$ (by the reverse triangle inequality), there exists $C>0$ such that for every such $k$ we have $|b|_{Lip}\leq C$.

    For convenience, we set $\varepsilon:=W_1(\mu_{\varphi_1},\mu_{\varphi_2})$. Of course, we may assume that $\varepsilon>0$, for otherwise Theorem \ref{thm: Anosov Wasserstein} follows directly from Theorem \ref{thm: Bowen ES Anosov}. It suffices to prove
    \begin{equation*}
        \left|\int_{U_r(x)}b\ d\mu_{\varphi_1,x}^{u,\chi}-\int_{U_r(x)}b\ d\mu_{\varphi_2,x}^{u,\chi}\right|\leq C\varepsilon^\gamma,
    \end{equation*}
    uniformly for such $b$. We now want to fix a product rectangle around $x$.
    We fix a size parameter $\delta>0$, independent of $x$ and which will be specified later, and we let $V^s_x=\{y\in W^s(x)\ |\ d^s_x(x,y)<\delta\}$. Let $R=[U_r(x),V^s_x]$ and $V^u_y=H_{x,y}^s(U_r(x))$. For $i=1,2$, take the Rokhlin disintegration
    \begin{equation*}
        \mu_{\varphi_i}|_R=\int_{V^s_x}\lambda_{i,y}^{u,R}\ d\lambda_{i,x}^{s,R}(y),
    \end{equation*}
    where the conditionals are normalized so that $\lambda_{i,y}^{u,R}(V^u_y)=1$. By our discussion in Section \ref{sec: Conditional Measures}, we may assume that the conditionals exist for every $y\in V^s_x$. Set
    \begin{equation*}
        D_{i,\chi}(x)=\int\chi_x\ d\lambda_{i,x}^{u,R}.
    \end{equation*}
    We renormalize the Rokhlin disintegration by $D_{i,\chi}(x)$:
    \begin{equation*}
        \Tilde{\lambda}_{i,y}^{u,R}:=\frac{\lambda_{i,y}^{u,R}}{D_{i,\chi}(x)},\ \Tilde{\lambda}_{i,x}^{s,R}=D_{i,\chi}(x)\lambda_{i,x}^{s,R}
    \end{equation*}
    By design $\Tilde{\lambda}_{i,x}^{u,R}=\mu_{\varphi_i,x}^{u,\chi}$, but note that for $y\neq x$, we typically have $\Tilde{\lambda}_{i,y}^{u,R}\neq\mu_{\varphi_i,y}^{u,\chi}$. Our new Rokhlin disintegration reads
    \begin{equation*}
        \mu_{\varphi_i}|_R=\int_{V^s_x}\Tilde{\lambda}_{i,y}^{u,R}\ d\Tilde{\lambda}_{i,x}^{s,R}.
    \end{equation*}
    By Lemma \ref{lem: Abs Continuity of Conditionals}, we have 
    \begin{equation*}
        (H_{x,y}^s)_*\Tilde{\lambda}_{i,x}^{u,R}=\rho^{-1}_{i,x,y}\Tilde{\lambda}_{i,y}^{u,R},
    \end{equation*}
    where $\rho_{i,x,y}\colon U_r(x)\to\mathbb{R}$ and its inverse are uniformly $\beta_1$-H\"older continuous: there exist $C>0$, $0<\beta_1\le1$ such that $\|\rho_{i,x,y}^{\pm1}-1\|_{C^0}\leq Cd(x,y)^{\beta_1}$. Then for $b(z)$ as before, we have 
    \begin{equation*}
        \int_{V^u_y}b\circ (H_{x,y}^s)^{-1}\ d\Tilde{\lambda}_{i,y}^{u,R}=\int_{U_r(x)}b(z)\cdot\rho_{i,x,y}^{-1}(z)\ d\mu_{\varphi_i,x}^{u,\chi}.
    \end{equation*}
    Since $d(x,y)\leq2\delta$, $\|\rho_{i,x,y}^{-1}-1\|_{C^0}\leq Cd(x,y)^{\beta_1}\leq C\delta^{\beta_1}$, and so 
    
    \begin{align*}
        \left|\int_{V^u_y}b\circ(H_{x,y}^s)^{-1}\ d\Tilde{\lambda}_{i,y}^{u,R}-\int_{U_r(x)}b\ d\mu_{\varphi_i,x}^{u,\chi}\right|
        &=\left|\int_{U_r(x)}b(z)[\rho_{i,x,y}^{-1}(z)-1]\ d\mu_{\varphi_i,x}^{u,\chi}(z)\right|\\
        &\leq C\delta^{\beta_1}\int_{U_r(x)}|b|\ d\mu_{\varphi_i,x}^{u,\chi}.
    \end{align*}

    Recall that $|b|\leq C\chi_x$ and $\int\chi_xd\mu_{\varphi_i,x}^{u,\chi}=1$. Therefore
    \begin{equation}
        \label{eqn: Integral Holonomy Estimate1}
        \int_{V^u_y}b\circ(H_{x,y}^s)^{-1}\ d\Tilde{\lambda}_{i,y}^{u,R}=\int_{U_r(x)}b\ d\mu_{\varphi_i,x}^{u,\chi}+O(\delta^{\beta_1}),
    \end{equation}
    where $O(\delta^{\beta_1})$ is uniform over $y\in V^s_x$ and $x\in M$ with rectangles constructed in the described manner.

    We now want to extend $b(z)$ in the stable direction. We choose another smooth cutoff function $\zeta\colon [0,\infty)\to[0,1]$ such that
    \begin{equation*}
        \zeta(t)=\begin{cases}
            1,\ t\le\frac{1}{4}\\
            0,\ t\ge\frac{1}{2}.
        \end{cases}
    \end{equation*}
    For $0<\delta\ll1$, define 
    \begin{equation*}
        \zeta_{\delta,x}(y)=\zeta(\frac{d^s_x(x,y)}{\delta}),\ y\in V^s_x.    
    \end{equation*}
    It follows that $\zeta_{\delta,x}$ is supported on the stable $\frac{\delta}{2}$-neighborhood of $x$ and equals $1$ on the stable $\frac{\delta}{4}$-neighborhood.

    Recall the product parameterization $\Psi_x(z,y)=[z,y]=H_{x,y}^s(z)$, $z\in U_r(x)$, $y\in V^s_x$. From our leafwise function $b$, define
    \begin{equation}
        \label{eqn: Stable extended test function}
        F_{b,\delta}(\Psi_x(z,y)):=b(z)\zeta_{\delta,x}(y),
    \end{equation}
    and let 
    \begin{equation}
        \label{eqn: Stable extended Cutoff Function}
        F_{\chi,\delta}(\Psi_x(z,y)):=\chi_x(z)\zeta_{\delta,x}(y),
    \end{equation}
    be the corresponding normalization function. By construction, the supports of these functions lie strictly inside $R$, so we may extend both functions by setting them equal to $0$ outside of $R$. Note that the functions $F_{b,\delta}$ and $F_{\chi,\delta}$ depend only on the geometry of the local stable and unstable foliations (hence on $f$), $x$, $b$, and $\delta$, but not on the index $i$. Thus they can be used as common test functions for $\mu_{\varphi_1}$ and $\mu_{\varphi_2}$.

    We would now like to recover, up to a suitable error, the integrals of $b$ with respect to $\mu_{\varphi_i,x}^{u,\chi}$ in terms of the integrals of $F_{b,\delta}$ and $F_{\chi,\delta}$ with respect to $\mu_{\varphi_i}$. Let
    \begin{equation*}
        a_i:=\int_{U_r(x)}b\ d\mu_{\varphi_i,x}^{u,\chi}.
    \end{equation*}
    By \eqref{eqn: Integral Holonomy Estimate1}, for any $y\in V^s_x$,
    \begin{equation}
    \label{eqn: Bound on translated test function}
        \int_{V^u_y}b\circ(H_{x,y}^s)^{-1}\ d\Tilde{\lambda}_{i,y}^{u,R}=a_i+O(\delta^{\beta_1}).
    \end{equation} 
    Similarly, since $\int\chi_x\ d\mu_{\varphi_i,x}^{u,\chi}=1$,
    \begin{equation*}
        \int_{V^u_y}\chi_x\circ(H_{x,y}^s)^{-1}\ d\Tilde{\lambda}_{i,y}^{u,R}=1+O(\delta^{\beta_1}).
    \end{equation*}
    Now define
    \begin{equation*}
        A_{i,b}(\delta):=\int_M F_{b,\delta}\ d\mu_{\varphi_i},\ A_{i,\chi}(\delta):=\int_M F_{\chi,\delta}\ d\mu_{\varphi_i}.
    \end{equation*}
    By the Rokhlin disintegration, we see that
    \begin{equation*}
        A_{i,b}(\delta)=\int_R F_{b,\delta}\ d\mu_{\varphi_i}=\mu_{\varphi_i}(R)\cdot\int_{V^s_x}\zeta_{\delta,x}(y)\int_{V^u_y}b\circ(H_{x,y}^s)^{-1}\ d\Tilde{\lambda}_{i,y}^{u,R} d\Tilde{\lambda}_{i,x}^{s,R}(y).
    \end{equation*}
    Let
    \begin{equation}
        \label{eqn: Transversal Mass}
        T_i(\delta):=\mu_{\varphi_i}(R)\cdot\int_{V^s_x}\zeta_{\delta,x}(y)\ d\Tilde{\lambda}_{i,x}^{s,R}(y).
    \end{equation}
    By \eqref{eqn: Bound on translated test function}, we have
    \begin{equation}
        \label{eqn: Asymptotics of extended test function}
        A_{i,b}(\delta)=(a_i+O(\delta^{\beta_1}))T_i(\delta),
    \end{equation}
    and likewise
    \begin{equation}
        \label{eqn: Asymptotics of extended normalization function}
        A_{i,\chi}(\delta)=(1+O(\delta^{\beta_1}))T_i(\delta).
    \end{equation}

    \begin{lemma}
        \label{lem: Relating conditional integral to extended integral}
        For all $\delta>0$ sufficiently small,
        \begin{equation}
            \label{eqn: Relating conditional integral to extended integral}
            a_i=\frac{A_{i,b}(\delta)}{A_{i,\chi}(\delta)}+O(\delta^{\beta_1}).
        \end{equation}
    \end{lemma}
    \begin{proof}
        Let $A_{i,b}(\delta)=(a_i+r_i)T_i(\delta)$, $A_{i,\chi}(\delta)=(1+s_i)T_i(\delta)$, $|r_i|,|s_i|\leq C\delta^{\beta_1}$.
    Suppose $\delta$ is small enough so that $|r_i|,|s_i|\leq \frac{1}{2}$. Then 
    \begin{equation*}
        \frac{A_{i,b}(\delta)}{A_{i,\chi}(\delta)}-a_i=\frac{a_i+r_i}{1+s_i}-a_i=\frac{r_i-a_is_i}{1+s_i}.
    \end{equation*}
    Since $|s_i|\leq\frac{1}{2}$, $|1+s_i|\geq\frac{1}{2}$, so
    \begin{equation*}
        \left| \frac{A_{i,b}(\delta)}{A_{i,\chi}(\delta)}-a_i\right|
        \leq 2(|r_i|+|a_i||s_i|)\leq 2(C\delta^{\beta_1}+|a_i|\cdot C\delta^{\beta_1}).
    \end{equation*}
    Since $|b|\leq C\chi_x$ and $\int\chi_x d\mu_{\varphi_i,x}^{u,\chi}=1$, we have $|a_i|\leq C$ uniformly, giving the desired bound.      
    \end{proof}

    In order to relate the integrals $A_{i,b}, A_{i,\chi}$ to the Wasserstein distance $W_1(\mu_{\varphi_1},\mu_{\varphi_2})$, we need to determine the regularity of the functions $F_{b,\delta}, F_{\chi,\delta}$. 
    We can write
    \begin{equation}
        \label{eqn: Projection Expression for Extension}
        F_{b,\delta}(q)=b([q,x])\zeta(\frac{d^s_x(x,[x,q])}{\delta}).
    \end{equation}
    Since $b$ is uniformly Lipschitz and the bracket map $q\to[q,x]$ is uniformly $\kappa$-H\"older, $|b\circ[\cdot,x]|_{C^{\kappa}}\leq C$ is uniformly bounded. Moreover, since the $C^1$ seminorm of $t\mapsto\zeta(\frac{t}{\delta})$ is uniformly $O(\delta^{-1})$, we have for some uniform $C>0$
    \begin{equation*}
        \left|\zeta(\frac{d^s_x(x,[x,\cdot])}{\delta})\right|_{C^\kappa}\leq C\delta^{-1}.
    \end{equation*}
    The same analysis holds for $F_{\chi,\delta}$, and we find for a uniform $C>0$
    \begin{equation}
        \label{eqn: Holder bounds on extensions}
        |F_{b,\delta}|_{C^\kappa},|F_{\chi,\delta}|_{C^\kappa}\leq C\delta^{-1}.
    \end{equation}
    Since these functions are not Lipschitz, we will need the following consequence of Kantorovich duality \cite{Kantorovich2006OnTT} and Jensen's inequality.
    \begin{lemma}
        \label{lem: Wasserstein for Holder Functions}
        Suppose $F\colon M\to\mathbb{R}$ is $\kappa$-H\"older continuous for $0<\kappa<1$. Then
        \begin{equation}
            \label{eqn: Wasserstein for Holder Functions}
            \left|\int F\ d\mu_{\varphi_1}-\int F\ d\mu_{\varphi_2}\right|\leq |F|_{C^\kappa}W_1(\mu_{\varphi_1},\mu_{\varphi_2})^\kappa.
        \end{equation}
    \end{lemma}
    Applying this to the functions $F_{b,\delta}$ and $F_{\chi,\delta}$ and recalling $\varepsilon=W_1(\mu_{\varphi_1},\mu_{\varphi_2})$, we have
    \begin{equation}
        |A_{1,b}(\delta)-A_{2,b}(\delta)|\leq C\delta^{-1}\varepsilon^\kappa \label{eqn: Wasserstein of Ext Test} 
    \end{equation}
    \begin{equation}
        \label{eqn: Wasserstein of Ext Normalization}
        |A_{1,\chi}(\delta)-A_{2,\chi}(\delta)|\leq C\delta^{-1}\varepsilon^\kappa.  
    \end{equation}

    We want to estimate
    \begin{equation*}
        a_1-a_2=\frac{A_{1,b}(\delta)-A_{2,b}(\delta)}{A_{1,\chi}(\delta)}+A_{2,b}(\delta)\cdot\frac{A_{2,\chi}(\delta)-A_{1,\chi}(\delta)}{A_{1,\chi}(\delta)A_{2,\chi}(\delta)}+O(\delta^{\beta_1}).
    \end{equation*}
    It is therefore necessary to get lower bounds on $A_{i,\chi}(\delta)$. Because $\chi_x\equiv1$ on the unstable neighborhood $U_{r_0}(x)$, while $\zeta_{\delta,x}(y)\equiv1$ for $d^s_x(x,y)\leq\frac{\delta}{4}$, we have $F_{\chi,\delta}\equiv1$ on the rectangle
    \begin{equation*}
        Q(x,\delta):=\{H_{x,y}^s(z)\ |\ z\in U_{r_0}(x),\ d^s_x(x,y)\leq\frac{\delta}{4}\}.
    \end{equation*}
    Therefore  $A_{i,\chi}(\delta)\geq\mu_{\varphi_i}(Q(x,\delta))$.
    \begin{lemma}
        \label{lem: Lower bound on rectangle measure}
        There exist uniform constants $c,D>0$ such that
        \begin{equation}
            \label{eqn: Lower bound on rectangle measure}
            \mu_{\varphi_i}(Q(x,\delta))\geq c\delta^D.
        \end{equation}
    \end{lemma}
    \begin{proof}
        Consider the backwards Bowen ball
        $B^-_n(x,C_{B}^{-1}r_0)=\{q\in M\ |\ d(f^{-j}(q),f^{-j}(x))<C_{B}^{-1}r_0,\ 0\leq j<n\}$. For $j=n-1$,
        $d(f^{-(n-1)}(q),f^{-(n-1)}(x))<C_{B}^{-1}r_0$ implies
        \begin{equation*}
            d(f^{-(n-1)}([x,q]),f^{-(n-1)}(x))<C_{B}d(f^{-(n-1)}(q),f^{-(n-1)}(x))<r_0,
        \end{equation*}
       by \eqref{eqn: Bowen Bracket Estimate}. 
       Since $f$ contracts by a factor of $\lambda$ along stable leaves, it follows that
        \begin{equation*}
            d([x,q],x)\leq \lambda^{n-1}r_0.
        \end{equation*}
        Taking $j=0$ similarly requires the unstable component to be at most distance $r_0$ from $x$.
        We choose $n$ minimal so that $\lambda^{n-1}r_0\leq\frac{\delta}{4}$; that is $n=\lceil 1-\frac{\log(4r_0)}{\log\lambda}+\frac{\log\delta}{\log\lambda}\rceil=O(|\log\delta|)$. For this choice of $n$, we have $B^-_n(x,C_{B}^{-1}r_0)\subset Q(x,\delta)$. Let $\tilde r:=C_{B}^{-1}r_0>0$, and suppose that $r_0$ was chosen small enough for the Gibbs property \eqref{eqn: Anosov Gibbs Property} for $\mu_{\varphi_i}$ to apply on Bowen balls of radius $\tilde r$ with constant $C_{i,\Tilde{r}}\geq1$ (otherwise we simply shrink the initial choice of $r>0$). Since $f^{-(n-1)}B_n^-(x,\tilde r)=B_n(f^{-(n-1)}(x),\tilde r)$, we can obtain a lower bound on the measures by the Gibbs property and $f$-invariance of $\mu_{\varphi_i}$:
        \begin{equation}
            \label{eqn: Gibbs Lower Bound on Rectangle}
            \mu_{\varphi_i}(B_n^-(x,\Tilde{r}))\geq C_{i,\Tilde{r}}^{-1}e^{S_n\varphi_i(f^{-(n-1)}(x))-nP(\varphi_i)}.
        \end{equation}
        Because our potentials lie in a bounded H\"older class, $\|\varphi_i\|_{C_0}$, $|P(\varphi_i)|$, and $C_{i,\Tilde{r}}$ are uniformly bounded by Proposition \ref{prop: Anosov Gibbs}. Consequently, there exists $C_1>0$ such that 
        \begin{equation*}
            \mu_{\varphi_i}(B_n^-(x,\Tilde{r}))\geq C_{i,\Tilde{r}}^{-1}e^{-C_1n}.
        \end{equation*}
        Since $n=O(|\log\delta|)$ uniformly, $C_{i,\Tilde{r}}^{-1}e^{-C_1n}\geq c\delta^D$ for some uniform $c,D>0$. Together with \eqref{eqn: Gibbs Lower Bound on Rectangle}, this completes the proof.
    \end{proof}
    Notice that pointwise since $|b|\leq C\chi_x$, we have $|F_{b,\delta}|\leq CF_{\chi,\delta}$, and hence $|A_{i,b}(\delta)|\leq CA_{i,\chi}(\delta)$. Therefore
    \begin{align}
    \label{eqn: Unbalanced bound on conditional Wasserstein}
      \nonumber  |a_1-a_2|&\leq\frac{|A_{1,b}(\delta)-A_{2,b}(\delta)|}{A_{1,\chi}(\delta)}+C\frac{|A_{1,\chi}(\delta)-A_{2,\chi}(\delta)|}{A_{1,\chi}(\delta)}+O(\delta^{\beta_1})\\
        &\leq C\delta^{-(D+1)}\varepsilon^\kappa+C\delta^{\beta_1}.
    \end{align}
    We now must optimize the choice of $\delta$ as a function of $\varepsilon$. We balance the terms
    \begin{equation*}
        \delta^{-(D+1)}\varepsilon^\kappa=\delta^{\beta_1}\Rightarrow \delta=\varepsilon^{\frac{\kappa}{{\beta_1}+D+1}}.
    \end{equation*}
    This gives \begin{equation}
        |a_1-a_2|\leq C\varepsilon^\gamma,
    \end{equation}
    where
    \begin{equation}
        \label{eqn: Exponent for Wasserstein comparison}
        \gamma:=\frac{{\beta_1}\kappa}{{\beta_1}+D+1}.
    \end{equation}
    Therefore
  \begin{equation*}
        \left|\int_{U_r(x)}k\ d\nu_{1,x}^{u}-\int_{U_r(x)}k\ d\nu_{2,x}^{u}\right|\leq C\varepsilon^\gamma,
    \end{equation*}
    and taking the supremum over such $k$ gives
    \begin{equation*}
        W_1^u(\nu_{1,x}^u,\nu_{2,x}^u)\leq CW_1(\mu_{\varphi_1},\mu_{\varphi_2})^\gamma,
    \end{equation*}
    as desired.
\end{proof}

    We are now ready to prove Theorem \ref{thm: Anosov Wasserstein}.
    \begin{proof}[Proof of Theorem \ref{thm: Anosov Wasserstein}]
        Fix $x\in M$ arbitrarily.
        Let $k_x\colon U_r(x)\to\mathbb{R}$ be given by $k_x(z)=e^{-\hat{\varphi}_{2,\chi}(x)}\chi_{f(x)}(f(z))$. Notice that 
        $\supp(k_x)=\supp(\chi_{f(x)}(f(z)))=f^{-1}(\supp(\chi_{f(x)}(\cdot)))=f^{-1}(U_{r_1}(f(x)))\subset U_{r_0}(x)$. Thus
        $k_x(z)=k_x(z)\chi_x(z)$ and so
        \begin{equation*}
            \int k_x(z)\ d\mu_{\varphi_i,x}^{u,\chi}=\int k_x(z)\ d\nu_{i,x}^u.
        \end{equation*}
    Therefore, if we integrate with respect to $\nu_{2,x}^u$,
    \begin{equation*}
         \int k_x(z)\ d\nu_{2,x}^u=\int k_x(z)\ d\mu_{\varphi_2,x}^{u,\chi}=e^{-\hat{\varphi}_{2,\chi}(x)}\int_{U^1_r(x)}(\chi_{f(x)}\circ f)(z)\ d\mu_{\varphi_2,x}^{u,\chi}=e^{-\hat{\varphi}_{2,\chi}(x)}e^{\hat{\varphi}_{2,\chi}(x)}=1,
    \end{equation*}
    where in the penultimate equality we used the definition of $e^{\hat{\varphi}_{2,\chi}(x)}$ \eqref{eqn: Integral Def of Distinguished Jacobian}.
    Likewise, integrating with respect to $\nu_{1,x}^u$ gives
    \begin{equation*}
        \int k_x(z)\ d\nu_{1,x}^u=e^{-\hat{\varphi}_{2,\chi}(x)}\int_{U^1_r(x)}(\chi_{f(x)}\circ f)(z)\ d\mu_{\varphi_1,x}^{u,\chi}=e^{\hat{\varphi}_{1,\chi}(x)-\hat{\varphi}_{2,\chi}(x)}.
    \end{equation*}
    By Proposition \ref{prop: Leafwise Wasserstein Bound}, letting $\varepsilon=W_1(\mu_{\varphi_1},\mu_{\varphi_2})$, we therefore have
    \begin{equation*}
        \left|e^{\hat{\varphi}_{1,\chi}(x)-\hat{\varphi}_{2,\chi}(x)}-1\right|\leq C|k_x|_{Lip}\varepsilon^\gamma.
    \end{equation*}
        Furthermore, using the uniform bound from Proposition \ref{prop: Distinguished Jacobian}, we have
        \begin{equation*}
            |k_x|_{Lip}\leq \|(J_\chi\varphi_2)^{-1}\|_{C^0}|\chi_{f(x)}\circ f|_{Lip}\leq C|f|_{Lip}|\chi(d^u_x(x,\cdot))|_{Lip}\leq\Tilde{C},
        \end{equation*}
        for some uniform $\Tilde{C}>0$. Thus
        \begin{equation*}
            \left|e^{\hat{\varphi}_{1,\chi}(x)-\hat{\varphi}_{2,\chi}(x)}-1\right|\leq C\varepsilon^\gamma.
        \end{equation*}
        Taking logarithms gives
        \begin{equation*}
            \hat{\varphi}_{1,\chi}(x)-\hat{\varphi}_{2,\chi}(x)\leq  C\varepsilon^\gamma.
        \end{equation*}
       Interchanging the roles of $\hat \varphi_{1,\chi}(x)$ and $\hat\varphi_{2,\chi}(x)$, and noting that $x$ was chosen arbitrarily, yields the $C^0$ bound
        \begin{equation}
        \label{eqn: Anosov C0 bound}
           \| \hat{\varphi}_{1,\chi}-\hat{\varphi}_{2,\chi}\|_{C^0}\leq  C\varepsilon^\gamma.
        \end{equation}
        Finally, for any $0<\beta<\beta_1$, we interpolate between the $C^0$ bound \eqref{eqn: Anosov C0 bound} and the uniform $C^{\beta_1}$ bound coming from Proposition \ref{prop: Distinguished Jacobian} to get the following bound after appropriately decreasing $\gamma$:
        \begin{equation*}
           \| \hat{\varphi}_{1,\chi}-\hat{\varphi}_{2,\chi}\|_{C^\beta}\leq  C\varepsilon^\gamma.
        \end{equation*}
        In light of Proposition \ref{prop: Distinguished Cohomology Rep}, this is the desired estimate \eqref{eqn: Wasserstein Control over Cohomology Anosov}.
    \end{proof}

\printbibliography
\end{document}